\documentclass[a4paper,11pt]{amsart}

\usepackage{geometry}
\usepackage{amssymb,mathrsfs,amsmath,amsthm}
\usepackage{enumitem}
\usepackage{autobreak}
\allowdisplaybreaks
\usepackage{bm}
\usepackage{bbm}

\usepackage{graphicx}
\usepackage{color}
\usepackage{booktabs}
\usepackage{hyperref}
\usepackage{cleveref}
\usepackage{array}
\usepackage{tabularx}
\usepackage{float} 

\newtheorem{theorem}{Theorem}[section]
\newtheorem{lemma}{Lemma}[section]
\newtheorem{proposition}{Proposition}[section]
\newtheorem{corollary}{Corollary}[section]

\newtheorem{remark}{Remark}[section]

\theoremstyle{definition}

\numberwithin{equation}{section}
\numberwithin{figure}{section}

\makeatletter
\@namedef{subjclassname@2020}{\textup{2020} Mathematics Subject Classification}
\makeatother

\begin{document}

\title{Sharp Stability of the Serrin Problem for the $(n-1)$-Monge-Amp\`ere Equation}

\author{Xuanxuan Hu}
\address{Center for Mathematics and Interdisciplinary Sciences,
Fudan University, Shanghai 200433, China;
Shanghai Institute for Mathematics and Interdisciplinary Sciences
(SIMIS), Shanghai 200433, China
}
\email{25114020008@m.fudan.edu.cn}

\author{Feida Jiang$^*$}
\address{School of Mathematics and Shing-Tung Yau Center, Southeast University, Nanjing 211189, P. R. China; Shanghai Institute for Mathematics and Interdisciplinary Sciences, Shanghai 200433, P. R. China}
\email{jiangfeida@seu.edu.cn}

\author{Qing Zhao}
\address{School of Mathematics and Shing-Tung Yau Center, Southeast University, Nanjing 211189, P. R. China}
\email{zhao-qing@seu.edu.cn}


\date{\today}
\thanks{$^*$ Corresponding author: Feida Jiang.}


\begin{abstract}
In this paper, we study classical solutions to the Serrin problem for the $(n-1)$-Monge-Amp\`ere equation. 
We give a direct moving-plane proof of the rigidity result, and establish quantitative stability under perturbations of the Neumann boundary data. 
Furthermore, we obtain a linear radius-gap estimate and show that the linear rate is sharp.
\end{abstract}

\maketitle

\section{Introduction}
 
Let $\Omega\subset\mathbb R^n$, $n\ge2$, be a bounded connected
domain with outward unit normal $\nu$, and let $g:\partial\Omega\to(0,\infty)$. 
We consider the overdetermined problem
\begin{equation}\label{eq1}
\begin{cases}
\det\bigl(\Delta u\,I-D^2u\bigr)=1,
    & \text{in }\Omega,\\
u=0,
    & \text{on }\partial\Omega,\\
u_\nu=g,
    & \text{on }\partial\Omega.
\end{cases}
\end{equation}
For convenience in writing, we denote $B[u]=\Delta u\,I-D^2u$. 
The overdetermined problem itself automatically implies the admissibility of the classical solution, $B[u]>0$ (Lemma~\ref{lem:B-bound}).
When $g$ is constant, Theorem~\ref{thm:main1} identifies $\Omega$ as a ball and $u$ as the corresponding quadratic solution.
We mainly study the stability of this overdetermined problem under perturbations of $g$.

\subsection{Serrin-type overdetermined problems}

As early as 1971, Serrin \cite{Serrin1971} used the moving plane method to prove that if a smooth bounded domain admits a classical solution, then
\[
-\Delta v=1\quad\text{in }\Omega,\qquad
v=0,\quad v_\nu=\text{constant}\quad\text{on }\partial\Omega
\]
It must be a ball.
In the same year, Weinberger \cite{Weinberger1971} provided a different proof of the same problem based on $P$-functions and integral identities.
Subsequently, Gidas, Ni, and Nirenberg \cite{GidasNiNirenberg1979} used the moving planes method to study the symmetry and monotonicity of positive solutions of semilinear elliptic equations.

For $k$-Hessian equations, Brandolini et al. \cite{BrandoliniNitschSalaniTrombetti2008} established similar symmetry results.
For overdetermined problems related to Hessian equations and generalized Monge-Amp\`ere equations, see \cite{WangBao2015,EnacheMarrasPorru2021,MohammedPorru2022,EmamizadehLiuPorru2022}.
Birindelli and Demengel \cite{BirindelliDemengel2013} studied certain singular and degenerate operators. Silvestre and Sirakov \cite{SilvestreSirakov2015} proved symmetry for a class of rotation-invariant, uniformly elliptic operators.
In recent years, G\'alvez and Mira \cite{GalvezMira2021} have studied two-dimensional non-elliptic problems, while Wang and Wang \cite{WangWang2026} have investigated Hessian problems on exterior domains.

These rigidity results naturally lead to stability questions.
When the Neumann data is nearly constant, are the domain and the solution close to a ball and the corresponding solution?
This question has attracted considerable attention from many researchers.
For semilinear equations, Ciraolo, Magnanini, and Vespri \cite{CiraoloMagnaniniVespri2016} obtained Hölder stability estimates and proved a linear radius gap estimate expressed in terms of the Lipschitz seminorm of the normal derivative \cite{CiraoloMagnaniniVespriLinear2015}.
For the classical Serrin problem near a ball, Gilsbach and Onodera \cite{GilsbachOnodera2021} obtained linear estimates in the Hölder space by fixing the centroid and using a modified implicit function theorem.
For fully nonlinear equations, Brandolini et al. \cite{BrandoliniNitschSalaniTrombetti2009} studied the stability of Monge-Amp\`ere problems.
Sun, Ma, and Wo \cite{SunMaWo2025} addressed $k$-Hessian equations and Hessian quotient equations for which the boundary gradient norm is nearly constant.
Gavitone et al. \cite{GavitoneMasielloPaoliPoggesi2025} control the radial gap using the uniform deviation of $|Du|$ from its boundary average.

\subsection{The \texorpdfstring{$(n-1)$}{(n-1)}-Monge-Amp\`ere equation}

Let $\lambda_1,\ldots,\lambda_n$ be the eigenvalues of $D^2u$. The
eigenvalues of $B[u]$ are
\[
\mu_i=\Delta u-\lambda_i=\sum_{j\ne i}\lambda_j,
\qquad i=1,\ldots,n.
\]
Thus $\det B[u]=\prod_{i=1}^n\bigl(\sum_{j\ne i}\lambda_j\bigr)$
is the product of the sums of all but one eigenvalue, which explains
the name of the equation. In dimension two this product is
$\lambda_1\lambda_2=\det D^2u$, so \eqref{eq1} reduces to the
classical Monge-Amp\`ere overdetermined problem.

The operator has a counterpart in complex geometry. Yau \cite{Yau1978}
used the complex Monge-Amp\`ere equation to prescribe the volume form
of a metric in a fixed K\"ahler class, subject to the total-volume
condition. Fu, Wang and Wu
\cite{FuWangWu2010,FuWangWu2015} studied form-type Calabi--Yau equations
involving positive $(n-1,n-1)$-forms. Tosatti and Weinkove
\cite{TosattiWeinkove2017} solved the related Monge-Amp\`ere equation
for $(n-1)$-plurisubharmonic functions on compact K\"ahler manifolds.
Sz\'ekelyhidi, Tosatti and Weinkove \cite{SzekelyhidiTosattiWeinkove2017}
used a related equation with gradient terms to solve Gauduchon's
prescribed-volume conjecture on compact complex manifolds.

In the real setting, $\det B[u]$ is a symmetric function of the
Hessian eigenvalues, as in the framework of Caffarelli, Nirenberg and
Spruck \cite{CaffarelliNirenbergSpruck1985}. Jiao and Liu
\cite{JiaoLiu2023} obtained second-order estimates and solvability
for a class of related equations on Riemannian manifolds. For the real
$(n-1)$-Monge-Amp\`ere equation, Jiang, Ji and Li \cite{JiangJiLi2025}
obtained a generalized Keller--Osserman criterion for entire subsolutions.
Ji, Deng and Jiang \cite{JiDengJiang2025} studied solvability and
asymptotics for boundary blow-up solutions, with uniqueness under
additional assumptions.

For the planar reduction of \eqref{eq1}, two stability estimates
are relevant here. With no error in the equation and with the normal
derivative close to $1$, the estimate of
Brandolini et al.\ \cite[Eq.~(1.4)]{BrandoliniNitschSalaniTrombetti2009}
has exponent $2/5$ for the difference between the circumradius and
the inradius, which are defined using independently centered balls.
For the planar case $k=2$, Gavitone et al.\
\cite[Theorem~1.1]{GavitoneMasielloPaoliPoggesi2025} obtain a
square-root bound for the gap between concentric balls centered at
a minimum point of $u$. The defect in their estimate is the uniform
deviation of the normal derivative from its boundary average.
The linear estimate below uses the geometric and Laplacian bounds
specified in Theorem~\ref{thm:main2}.

Two features of the operator present difficulties in dimensions
$n\ge3$. The condition $B[u]>0$ allows negative eigenvalues of
$D^2u$, which limits the use of arguments based on convexity.
Also, the coefficient matrix obtained by linearizing $\det B[u]$
at a smooth admissible function need not be divergence-free.
The curvature integral identities based on the divergence-free
Newton tensors of the $k$-Hessian operators therefore do not
carry over directly.

We derive admissibility from the boundary conditions and use a
uniformly elliptic extension to apply the general symmetry theorem. For
stability, uniform geometric bounds and an upper bound for $\Delta u$
give compactness and reduce the small-defect case to a perturbation
of the unit ball. The volume and centroid constraints control the
constant and first-degree modes, and projected Robin estimates
control the remaining modes of the solution perturbation and the
boundary graph. This gives Sobolev estimates for sufficiently small
oscillation, with the higher-order estimate controlled by the
projected trace defect. Together with the diameter bound, it gives
a linear radius-gap estimate in terms of the oscillation of $g$.
An explicit ellipsoidal family shows that the linear radius-gap
exponent is optimal in a fixed admissible class.

\subsection{Main results}

We first state the rigidity result used in the compactness argument.
The symmetry conclusion also follows from Silvestre and Sirakov
\cite[Theorem~1.1]{SilvestreSirakov2015}, by extending the
operator to a uniformly elliptic operator on all symmetric matrices
that agrees with it on the Hessian range of the solution.
Section~\ref{sec:rigidity} checks the hypotheses of that theorem and
gives a direct moving-plane proof on the admissible cone.

\begin{theorem}\label{thm:main1}
Let $n\ge2$ and let $\Omega\subset\mathbb R^n$ be a bounded connected
domain with $\partial\Omega\in C^{2,1}$. Suppose that
$u\in C^{2,1}(\overline\Omega)$ satisfies \eqref{eq1} with constant
$g>0$. Then there exists $x_0\in\mathbb R^n$ such that
\[
\Omega=B_R(x_0),\qquad
u(x)=\frac{|x-x_0|^2-R^2}{2(n-1)},\qquad R=(n-1)g.
\]
\end{theorem}

The next theorem gives the linear radius-gap estimate for positive
Neumann data.

\begin{theorem}\label{thm:main2}
Fix $n\ge2$, $0<\alpha<1$ and $r_*,D_*,K_\Omega,L_*>0$.
Let $\Omega\subset\mathbb R^n$ be a bounded connected $C^{3,\alpha}$
domain with $\operatorname{diam}(\Omega)\le D_*$, and assume that
$\partial\Omega$ has a two-sided tubular neighborhood of radius $r_*$.
Suppose that there is a common chart radius
$r_{\mathrm{chart}}=r_{\mathrm{chart}}(r_*,K_\Omega)>0$ with the
following property. At each $p\in\partial\Omega$, after a rigid
motion taking $p$ to the origin and $T_p\partial\Omega$ to
$\{x_n=0\}$, the boundary is locally given by
$x_n=\varphi_p(x')$ for $x'\in B'_{r_{\mathrm{chart}}}$, where
\[
\varphi_p(0)=0,\qquad D\varphi_p(0)=0,\qquad
\|\varphi_p\|_{C^{3,\alpha}(B'_{r_{\mathrm{chart}}})}\le K_\Omega.
\]
Let $u\in C^2(\overline\Omega)$ satisfy \eqref{eq1} with
$g\in C^1(\partial\Omega)$, $g>0$, and suppose that
\begin{equation}\label{eq:uniform-laplacian-stability}
\sup_\Omega\Delta u\le L_*,
\end{equation}
then there exist $x_0\in\Omega$ and $0<r_-\le r_+$ such that
\[
B_{r_-}(x_0)\subset\Omega\subset B_{r_+}(x_0),\qquad {\rm and} \quad
r_+-r_-\le C\delta_\infty,
\]
where $C=C(n,\alpha,r_*,D_*,K_\Omega,L_*)>0$, and
$\delta_\infty
=\inf_{c\in\mathbb R}\|g-c\|_{L^\infty(\partial\Omega)}
=\frac12\operatorname{osc}_{\partial\Omega}g$.
\end{theorem}

For the solution and boundary estimates, let $\bar x$ be the centroid
of $\Omega$ and let $R_\Omega$ be the radius of a ball with the same
volume. We use the normalization
\[
\bar x=\frac1{|\Omega|}\int_\Omega x\,dx,
\quad R_\Omega=\left(\frac{|\Omega|}{|B_1|}\right)^{1/n},
\quad \widetilde\Omega=\frac{\Omega-\bar x}{R_\Omega},
\]
\[
\widetilde u(y)=R_\Omega^{-2}u(\bar x+R_\Omega y),
\qquad
u_0(y)=\frac{|y|^2-1}{2(n-1)},
\qquad
q_\Omega(x)=\frac{|x-\bar x|^2-R_\Omega^2}{2(n-1)}.
\]
Write $B_1=B_1(0)$, $S=S^{n-1}$ and
$\widetilde g=\widetilde u_{\widetilde\nu}$, where $\widetilde\nu$
is the outward unit normal to $\partial\widetilde\Omega$.
Fix a cutoff $\chi\in C^\infty([0,1])$ such that
\[
0\le\chi\le1,\qquad
\chi=0\quad\text{on }[0,1/2],\qquad
\chi=1\quad\text{on }[3/4,1].
\]
Constants and smallness thresholds involving the pullback are taken
with $\chi$ fixed. Suppose that
$\partial\widetilde\Omega=\{(1+h(\theta))\theta:\theta\in S\}$,
where $h\in C^{3,\alpha}(S)$ and
$\|h\|_\infty\|\chi+r\chi'\|_\infty<1$. Set
\begin{equation}\label{eq:graph-pullback-definitions}
\begin{gathered}
X_h(\theta)=(1+h(\theta))\theta,
\qquad
\Phi_h(r\theta)=r(1+\chi(r)h(\theta))\theta,\\
\zeta_h=(\widetilde u-u_0)\circ\Phi_h,
\qquad g_h=\widetilde g\circ X_h.
\end{gathered}
\end{equation}
The map $\Phi_h$ is the identity near the origin and has positive
radial derivative $1+(\chi+r\chi')h$. It is therefore a diffeomorphism
from $\overline{B_1}$ onto $\overline{\widetilde\Omega}$.

We denote by $\Pi_{\ge2}$ the projection onto spherical harmonics of
degree at least two, given by
\begin{equation}\label{eq:projection-definition}
\Pi_{\ge2}f
=f-\frac1{|S|}\int_Sf-\frac n{|S|}\sum_{i=1}^n\theta_i\int_S\theta_if.
\end{equation}
For distributions, the integrals in this formula are interpreted as
duality pairings.

\begin{proposition}\label{prop:local-stability}
Under the assumptions of Theorem~\ref{thm:main2}, fix $n<p<\infty$
and set $\gamma=1-n/p$. There exist $\eta_p>0$ and $C_p>0$ depending
only on the fixed parameters and $p$ such that the following holds.
Suppose that the normalized domain and solution admit the
representation in \eqref{eq:graph-pullback-definitions} and that
$\|h\|_{C^3(S)}+\|\zeta_h\|_{C^3(\overline{B_1})}<\eta_p$.
Then we have
\begin{equation}\label{eq:local-weak-stability}
\|\zeta_h\|_{W^{1,p}(B_1)}
+\|h\|_{W^{1-1/p,p}(S)}
\le C_p\|\Pi_{\ge2}g_h\|_{W^{-1/p,p}(S)}
\end{equation}
and
\begin{equation}\label{eq:local-strong-stability}
\|\zeta_h\|_{W^{2,p}(B_1)}
+\|h\|_{W^{2-1/p,p}(S)}
\le C_p\|\Pi_{\ge2}g_h\|_{W^{1-1/p,p}(S)}.
\end{equation}
In particular, we have
\begin{equation}\label{eq:weak-uniform-stability}
\|\zeta_h\|_{W^{1,p}(B_1)}
+\|h\|_{W^{1-1/p,p}(S)}
\le C_p\frac{\delta_\infty}{R_\Omega}.
\end{equation}
The bound in \eqref{eq:weak-uniform-stability} also holds for
$\|\zeta_h\|_{C^{0,\gamma}(\overline{B_1})}
+\|h\|_{C^{0,\gamma}(S)}$, with an adjustment of $C_p$.
\end{proposition}

A compactness argument gives the smallness required by
Proposition~\ref{prop:local-stability} when $\delta_\infty$ is
sufficiently small.

\begin{theorem}\label{thm:solution-boundary-stability}
Under the assumptions of Theorem~\ref{thm:main2}, fix $n<p<\infty$
and set $\gamma=1-n/p$. There are constants $\varepsilon_p,C_p>0$,
depending only on $n,\alpha,r_*,D_*,K_\Omega,L_*$ and $p$, with the
following properties. If $\delta_\infty<\varepsilon_p$, then
$\partial\widetilde\Omega=\{(1+h(\theta))\theta:\theta\in S\}$,
and the map $\Phi_h$ in \eqref{eq:graph-pullback-definitions} is a
diffeomorphism from $\overline{B_1}$ onto $\overline{\widetilde\Omega}$.
Moreover, we have
\[
\|\zeta_h\|_{W^{1,p}(B_1)}+\|h\|_{W^{1-1/p,p}(S)}
+\|\zeta_h\|_{C^{0,\gamma}(\overline{B_1})}
 +\|h\|_{C^{0,\gamma}(S)}
\le C_p\frac{\delta_\infty}{R_\Omega}.
\]
We also have
\[
\|\zeta_h\|_{W^{2,p}(B_1)}+\|h\|_{W^{2-1/p,p}(S)}
\le C_p\mathcal E_p,
\]
where
$\mathcal E_p:=\|\Pi_{\ge2}g_h\|_{W^{1-1/p,p}(S)}$.
The Sobolev--Morrey embeddings also give, after enlarging $C_p$
if necessary,
\[
\|\zeta_h\|_{C^{1,\gamma}(\overline{B_1})}
+\|h\|_{C^{1,\gamma}(S)}
\le C_p\mathcal E_p.
\]
Undoing the pullback by $\Phi_h$ and the normalization, we find
that the deviation from the quadratic profile $q_\Omega$ satisfies
\[
\|u-q_\Omega\|_{W^{1,p}(\Omega)}\le C_p\delta_\infty,
\qquad
{\rm and} \quad
\|u-q_\Omega\|_{W^{2,p}(\Omega)}\le C_p\mathcal E_p.
\]
\end{theorem}

Corollary~\ref{cor:Lp-defect-stability} gives a linear radius-gap
estimate and weak-norm estimates for the solution and boundary graph
in terms of the averaged $L^p$ distance of $g$ from constants.
Corollary~\ref{cor:Lipschitz-stability} controls the higher-order
norms of the solution and boundary graph by the Lipschitz seminorm
of $g$. The radius-gap bound in terms of this seminorm also follows
from Theorem~\ref{thm:main2} and
$\delta_\infty\le (D_*/2)[g]_{\operatorname{Lip}(\partial\Omega)}$.
The ellipsoidal family in
Section~\ref{sec:linear-rate-sharpness} shows that the linear exponent
for the radius gap is optimal for the uniform, averaged $L^p$ and
Lipschitz defects in a fixed admissible class.

\subsection{Organization of the paper}

Section~\ref{sec2} establishes admissibility, ellipticity, and uniform
bounds for the normalized solutions. Section~\ref{sec:rigidity}
proves Theorem~\ref{thm:main1}. In Section~\ref{sec:local-stability},
we combine geometric compactness with rigidity to reduce the
small-defect case to a perturbation of the unit ball. We then use
projected Robin estimates to prove the quantitative results. Section~\ref{sec:linear-rate-sharpness}
constructs the ellipsoidal family and compares its radius gap with
each of the three defects.

\section{Notation and Preliminaries}\label{sec2}

We introduce the notation and establish admissibility and ellipticity.
We then derive the uniform regularity and normalization bounds used
in the stability proof.

\subsection{Notation and boundary defects}
\label{subsec:notation}

Let $B_r(x)$ denote the open ball of radius $r$ centered at $x$, and
write $B_1=B_1(0)$ and $S=S^{n-1}=\partial B_1$. We denote the outward
unit normal by $\nu$ and the Hausdorff distance between nonempty
compact sets by $d_H$. We write $u_i=\partial_i u$,
$u_{ij}=\partial_{ij}u$ and $u_\nu=Du\cdot\nu$. 
The radial derivative
on $B_1$ and the tangential gradient on $S$ are denoted by $\partial_r$ and $\nabla_S$, respectively. 
We use $A\approx B$ to mean
$cA\le B\le CA$ for positive constants independent of the asymptotic
parameter. The constant $C$ may vary from line to line, with its
dependence specified in the relevant estimates.

\medskip\noindent\textbf{Matrices and nonlinear operators.}
Let $\operatorname{Sym}(n)$ be the space of real symmetric
$n\times n$ matrices, with inner product $A:B=\operatorname{tr}(AB)$.
For $A\in\operatorname{Sym}(n)$, set
\[
T(A)=(\operatorname{tr}A)I-A,\qquad
B[u]=T(D^2u)=\Delta u\,I-D^2u.
\]
On the admissible cone $\{A\in\operatorname{Sym}(n):T(A)>0\}$, define
$F(A)=[\det T(A)]^{1/n}$. We write its derivative as
\[
DF(A)[H]=\sum_{i,j=1}^n F^{ij}(A)H_{ij},
\qquad H\in\operatorname{Sym}(n).
\]
For a matrix field $A=(A_{ij})$, we use
$(\operatorname{div}A)_j=\sum_{i=1}^n\partial_i A_{ij}$. Matrix
inequalities are in the sense of quadratic forms, and repeated indices
are summed from $1$ to $n$.

\medskip\noindent\textbf{Normalization, function spaces, and projections.}
Let $\bar x$ and $R_\Omega$ be the centroid of $\Omega$ and the radius
of the ball of equal volume. We use the maps $X_h$ and $\Phi_h$, the
perturbation $\zeta_h$ and the boundary data $g_h$ from
\eqref{eq:graph-pullback-definitions}. Negative-order boundary spaces
are defined by duality. We write $\langle\cdot,\cdot\rangle$ for the
duality pairing on $S$ and interpret boundary integrals in the trace
sense.

\medskip\noindent\textbf{Boundary defects.}
In addition to $\delta_\infty$ defined in Theorem~\ref{thm:main2},
we use the
Lipschitz defect
\[
\delta:=[g]_{\operatorname{Lip}(\partial\Omega)}
=\sup_{\substack{x,y\in\partial\Omega\\ x\ne y}}
\frac{|g(x)-g(y)|}{|x-y|}
\]
and, for $n<p<\infty$, the averaged $L^p$ distance from constants
\[
\mathcal D_p(g;\Omega)
=\inf_{c\in\mathbb R}
\left(\frac{1}{|\partial\Omega|}
\int_{\partial\Omega}|g-c|^p\,dS\right)^{1/p}.
\]
If $\operatorname{diam}(\Omega)\le D_*$, then
\[
\mathcal D_p(g;\Omega)\le\delta_\infty\le\frac{D_*}{2}\delta.
\]
Consequently, Theorem~\ref{thm:main2} also gives $r_+-r_-\le C\delta$,
with $C$ depending only on the fixed parameters in that theorem.

\subsection{Admissibility and ellipticity}
\label{subsec:ellipticity}

The positive Neumann datum selects the admissible branch.

\begin{lemma}\label{lem:B-bound}
Let $n\ge2$ and let $\Omega\subset\mathbb R^n$ be a bounded connected
domain with $C^2$ boundary. If $u\in C^2(\overline\Omega)$ satisfies
\eqref{eq1} with $\nu$ the outward unit normal, then $B[u]>0$ on
$\overline\Omega$.
\end{lemma}

\begin{proof}
For any $P\in\partial\Omega$ and sufficiently small $t>0$,
$P-t\nu(P)\in\Omega$. The boundary conditions give
\[
u(P-t\nu(P))=-t g(P)+o(t)<0.
\]
Since $u=0$ on $\partial\Omega$, its minimum is attained at an interior
point $x_m$. At $x_m$ we have $D^2u(x_m)\ge0$, so the eigenvalues of
$B[u](x_m)$, given by $\mu_i=\sum_{j\ne i}\lambda_j$ in terms of the
eigenvalues $\lambda_j$ of $D^2u(x_m)$, are nonnegative. Their product
is one by \eqref{eq1}, so $B[u](x_m)>0$.

The set $\{x\in\Omega:B[u](x)>0\}$ is open by continuity. It is also
relatively closed, since at a limit point $B[u]$ is positive
semidefinite and has determinant one. Connectedness gives $B[u]>0$
in $\Omega$. The same argument applies at a point of $\partial\Omega$,
since $B[u]$ is continuous up to the boundary and $\det B[u]=1$ there
by continuity.
\end{proof}

\begin{theorem}\label{thm:C0-estimate}
Let $\Omega$ and $u$ satisfy the assumptions of Lemma~\ref{lem:B-bound}.
Then $\Delta u>0$ and $u<0$ in $\Omega$. If
$\Omega\subset B_{R_0}(x_c)$, then for each fixed $c_0>1/(n-1)$,
\[
\frac{c_0}{2}\bigl(|x-x_c|^2-R_0^2\bigr)\le u(x)\le 0
\quad\text{in }\Omega.
\]
In particular, $\|u\|_{L^\infty(\Omega)}\le c_0R_0^2/2$.
\end{theorem}

\begin{proof}
By Lemma~\ref{lem:B-bound}, $(n-1)\Delta u=\operatorname{tr}B[u]>0$.
The maximum principle and the zero boundary value give $u<0$ in
$\Omega$. In the containing ball, set
$q(x)=c_0(|x-x_c|^2-R_0^2)/2$. Then $q\le u$ on $\partial\Omega$ and
\[
D^2q=c_0I,\qquad B[q]=(n-1)c_0I,\qquad \det B[q]>1.
\]
If $q-u$ attained a positive maximum at $x_*\in\Omega$, then
$P=D^2u(x_*)-D^2q\ge0$. Since $T(P)\ge0$, we would have
$B[u](x_*)\ge B[q]>0$. Monotonicity of the determinant on the positive
definite cone would give
\[
1=\det B[u](x_*)\ge\det B[q]=((n-1)c_0)^n>1.
\]
Thus $q\le u$ in $\Omega$, and the stated bound follows.
\end{proof}

The eigenvalues of $B[u]$ can be bounded in terms of the maximum
of $\Delta u$.

\begin{theorem}\label{thm:B-uniform}
Suppose that $\Omega$ and $u$ satisfy the assumptions of
Lemma~\ref{lem:B-bound}. Set
\[
L=\max_{\overline\Omega}\Delta u,\qquad M=(n-1)L,\qquad
m=M^{-(n-1)}.
\]
Then $0<m\le M<\infty$ and
\begin{equation}\label{eq:B-individual-explicit}
mI\le B[u]\le MI\qquad\text{on }\overline\Omega.
\end{equation}
\end{theorem}

\begin{proof}
By Lemma~\ref{lem:B-bound}, the eigenvalues $\mu_i$ of $B[u]$ are
positive. They satisfy $\prod_i\mu_i=1$ and
$\sum_i\mu_i=(n-1)\Delta u\le M$ on $\overline\Omega$. Hence
$\mu_i\le M$ and
\[
\mu_i=\left(\prod_{j\ne i}\mu_j\right)^{-1}
\ge M^{-(n-1)}=m,
\]
which proves \eqref{eq:B-individual-explicit}.
\end{proof}

With the notation of Subsection~\ref{subsec:notation}, the equation
is $F(D^2u)=1$ on the admissible cone. Differentiating the determinant
with $DT(A)[H]=(\operatorname{tr}H)I-H$ gives
\[
DF(A)[H]=\frac1n(\det T(A))^{1/n}
\operatorname{tr}\!\left[
T(A)^{-1}\bigl((\operatorname{tr}H)I-H\bigr)\right].
\]
Thus
\begin{equation}\label{eq:Fij}
\bigl(F^{ij}(A)\bigr)=\frac1n(\det T(A))^{1/n}
\bigl[(\operatorname{tr}T(A)^{-1})I-T(A)^{-1}\bigr].
\end{equation}
At $A=D^2u(x)$, the factor $(\det T(A))^{1/n}$ equals one. If
$\mu_1,\ldots,\mu_n$ are the eigenvalues of $B[u](x)$, the eigenvalues
of $(F^{ij}(D^2u(x)))$ are $n^{-1}\sum_{j\ne i}\mu_j^{-1}$.
It follows from Theorem~\ref{thm:B-uniform} that
\[
\frac{n-1}{nM}|\xi|^2\le F^{ij}(D^2u(x))\xi_i\xi_j
\le\frac{n-1}{nm}|\xi|^2
\qquad(x\in\overline\Omega,\ \xi\in\mathbb R^n).
\]
Thus the equation is uniformly elliptic along the given solution.

\subsection{Uniform regularity and normalization}
\label{subsec:uniform-regularity}
\label{subsec:stability-normalization}

The Laplacian bound \eqref{eq:uniform-laplacian-stability} gives the
uniform regularity needed for compactness and for the coefficient
estimates in the perturbation argument.

\begin{lemma}
\label{lem:regularity-from-laplacian}
Let $\Omega$ satisfy the geometric hypotheses of
Theorem~\ref{thm:main2}, and let $u\in C^2(\overline\Omega)$ satisfy
\[
\det B[u]=1 \quad\text{in }\Omega,
\qquad
u=0,\quad u_\nu>0 \quad\text{on }\partial\Omega.
\]
If $\sup_\Omega\Delta u\le L_*$, then there exist
$\alpha_0\in(0,\alpha)$ and $K_0>0$, depending only on
$n,\alpha,r_*,D_*,K_\Omega,L_*$, such that
\begin{equation}\label{eq:derived-C3alpha-bound}
u\in C^{3,\alpha_0}(\overline\Omega),
\qquad
\|u\|_{C^{3,\alpha_0}(\overline\Omega)}\le K_0.
\end{equation}
\end{lemma}

\begin{proof}
By Lemma~\ref{lem:B-bound}, $B[u]>0$ on $\overline\Omega$.
Set $M=\max\{1,(n-1)L_*\}$ and $m=M^{-(n-1)}$.
Since $\operatorname{tr}B[u]=(n-1)\Delta u\le M$ and $\det B[u]=1$,
\begin{equation}\label{eq:laplacian-spectral-bounds}
mI\le B[u]\le MI\qquad\text{on }\overline\Omega.
\end{equation}
In particular, the identity
$D^2u=\frac{\operatorname{tr}B[u]}{n-1}I-B[u]$ gives a uniform
Hessian bound. Theorem~\ref{thm:C0-estimate} and the global gradient
estimate for $\Delta u=f$ with zero Dirichlet data, applied with
$f=\Delta u\in(0,L_*]$, also give a uniform $C^1$ bound.

\smallskip
\noindent\textit{A globally elliptic extension.}
On the cone $\{A:T(A)>0\}$, set $G(A)=\log\det T(A)$, where
$T(A)=(\operatorname{tr}A)I-A$. The operator $G$ is smooth and concave.
With the matrix inner product used above, its derivative is
\[
DG(A)=\operatorname{tr}\bigl(T(A)^{-1}\bigr)I-T(A)^{-1}.
\]
The set
$\mathcal K=\{A\in\operatorname{Sym}(n):\tfrac m2 I\le T(A)\le 2MI\}$
is compact and convex because $T$ is a linear isomorphism. Define
\[
\widehat G(A)=\inf_{H\in\mathcal K}
\{G(H)+DG(H):(A-H)\},
\qquad A\in\operatorname{Sym}(n).
\]
Concavity of $G$ gives $G(A)\le\widehat G(A)$ on $\mathcal K$, and
taking $H=A$ gives equality there. For $H\in\mathcal K$, the
eigenvalues of $DG(H)$ are sums of $n-1$ reciprocals of eigenvalues of
$T(H)$. Hence
\[
\frac{n-1}{2M}I\le DG(H)\le\frac{2(n-1)}m I.
\]
Taking the infimum of the affine functions defining $\widehat G$,
we obtain a concave operator satisfying, for $P\ge0$,
\[
\frac{n-1}{2M}\operatorname{tr}P
\le \widehat G(A+P)-\widehat G(A)
\le\frac{2(n-1)}m\operatorname{tr}P.
\]
By \eqref{eq:laplacian-spectral-bounds}, $D^2u\in\mathcal K$ and
$\widehat G(D^2u)=G(D^2u)=0$ in $\Omega$.

\smallskip
\noindent\textit{The global $C^{2,\beta}$ estimate.}
Write $G_0(A)=\widehat G(A)-\widehat G(0)$, so
$G_0(0)=0$ and $G_0(D^2u)=-\widehat G(0)$, with
$|\widehat G(0)|\le C$. The operator is independent of the spatial
variable, the right-hand side is constant, and the Dirichlet datum
is zero. Let $\beta_{\partial}>0$ be the exponent for the boundary
quadratic expansion in \cite[Theorem~1.2]{SilvestreSirakovBoundary2014},
applied on the uniform boundary neighborhoods. Let
$\beta_{\mathrm{int}}>0$ be the exponent in the interior
Evans--Krylov estimate for viscosity solutions of concave uniformly
elliptic equations with the ellipticity bounds above. We fix
\[
0<\beta<\min\{\alpha,\beta_{\partial},\beta_{\mathrm{int}}\}.
\]
Decreasing the exponents in the two estimates to $\beta$ gives
bounds with constants depending only on the fixed parameters.

For $P\in\partial\Omega$, the boundary expansion supplies a
quadratic polynomial $Q_P$ such that
\[
|u(z)-Q_P(z)|\le C|z-P|^{2+\beta}
\]
for $z\in\overline\Omega$ in a neighborhood of $P$ of uniform size.
The boundary Hessians $H_P=D^2Q_P$ satisfy
$|H_P-H_Q|\le C|P-Q|^\beta$ on each such boundary patch. The same
bound for arbitrary $P,Q\in\partial\Omega$ follows by using the
uniform Hessian bound when their distance exceeds a fixed patch
radius. Since $u\in C^2(\overline\Omega)$, comparison with its
Taylor expansion gives $H_P=D^2u(P)$ and $\widehat G(H_P)=0$.

Let $x\in\Omega$ be close to $\partial\Omega$, set
$d=\operatorname{dist}(x,\partial\Omega)$, and choose a nearest
boundary point $P$. On $B_{1/2}$ define
\[
w(y)=d^{-2-\beta}(u-Q_P)(x+dy),\qquad
G_{P,d}(A)=d^{-\beta}
\bigl(\widehat G(H_P+d^\beta A)-\widehat G(H_P)\bigr).
\]
The boundary expansion gives $\|w\|_{L^\infty(B_{1/2})}\le C$, and
$G_{P,d}(D^2w)=0$. The rescaled operator is concave, has the
ellipticity bounds of $\widehat G$, and vanishes at $0$.
The interior Evans--Krylov estimate therefore gives
$\|w\|_{C^{2,\beta}(\overline{B_{1/4}})}\le C$. Scaling back yields
\[
|D^2u(x)-H_P|\le Cd^\beta,
\qquad
[D^2u]_{C^\beta(B_{d/4}(x))}\le C.
\]
For points $x,y\in\Omega$, put $d_x=\operatorname{dist}(x,\partial\Omega)$,
$d_y=\operatorname{dist}(y,\partial\Omega)$ and $\rho=|x-y|$.
Assume $d_x\le d_y$. When $d_x$ is small and $\rho<d_x/4$,
the local seminorm estimate gives $|D^2u(x)-D^2u(y)|\le C\rho^\beta$. If $\rho\ge d_x/4$ and
$\rho$ is sufficiently small, then $d_x\le4\rho$ and $d_y\le5\rho$.
Nearest boundary points $P_x,P_y$ satisfy $|P_x-P_y|\le10\rho$.
Applying the estimates at $x,y$ and on the boundary gives
\[
|D^2u(x)-D^2u(y)|
\le C\bigl(d_x^\beta+|P_x-P_y|^\beta+d_y^\beta\bigr)
\le C\rho^\beta.
\]
Interior estimates on balls of fixed radius away from the boundary
and the uniform Hessian bound for larger separations then give
$\|u\|_{C^{2,\beta}(\overline\Omega)}\le C$.

\smallskip
\noindent\textit{Differentiation of the original equation.}
We now use the smooth operator $G$ to obtain the third derivatives.
For an interior difference quotient
$u_h(x)=(u(x+he_k)-u(x))/h$, subtraction of the two equations gives
\[
a_h^{ij}(u_h)_{ij}=0,\qquad
a_h^{ij}(x)=\int_0^1 G^{ij}\bigl((1-s)D^2u(x)+sD^2u(x+he_k)\bigr)\,ds.
\]
The segment lies in $\mathcal K$. The coefficients are uniformly
elliptic and uniformly bounded in $C^\beta$, independently of $h$.
Interior Schauder estimates and the limit $h\to0$ give
$\partial_k u\in C^{2,\beta}_{\mathrm{loc}}(\Omega)$, with uniform
bounds on balls of fixed radius away from the boundary.

Near a boundary point take a flattening chart $y=\Phi(x)$ and set
$v=u\circ\Phi^{-1}$. After restriction to a fixed smaller
neighborhood, the charts and their inverses have uniform
$C^{3,\alpha}$ bounds by the geometric hypotheses. In the half-ball
$B_r^+=\{y\in B_r:y_n>0\}$, the equation and data take the form
\[
\mathcal G(y,Dv,D^2v)=0\quad\text{in }B_r^+,
\qquad
v=0\quad\text{on }\{y\in B_r:y_n=0\},
\]
where $\mathcal G(y,p,R)=G(H(y,p,R))$ and
\[
H(y,p,R)=D\Phi(x)^T R\,D\Phi(x)
+\sum_{b=1}^n p_b D^2\Phi_b(x),
\qquad x=\Phi^{-1}(y).
\]
Fix a tangential direction $e_a$, $1\le a\le n-1$, and write
$J(y)=(y,Dv(y),D^2v(y))$ and
$J_s(y)=(1-s)J(y)+sJ(y+he_a)$ for $0\le s\le1$.
The uniform $C^{2,\beta}$ estimate gives
$|J_s(y)-J(y)|\le C|h|^\beta$. By \eqref{eq:laplacian-spectral-bounds},
$T(H(J(y)))\ge mI$. Thus, for sufficiently small $|h|$, uniformly in
the boundary chart,
\[
T(H(J_s(y)))\ge\frac m2 I
\]
whenever both points belong to the chart. The matrices $H(J_s(y))$
are uniformly bounded and lie in a fixed compact subset of the
admissible cone.

The tangential difference quotient $w_h(y)=(v(y+he_a)-v(y))/h$
satisfies
\[
A_h^{ij}\partial_{ij}w_h+B_h^i\partial_iw_h=-F_h,
\]
where
\[
A_h^{ij}=\int_0^1\mathcal G_{R_{ij}}(J_s)\,ds,\qquad
B_h^i=\int_0^1\mathcal G_{p_i}(J_s)\,ds,\qquad
F_h=\int_0^1\mathcal G_{y_a}(J_s)\,ds .
\]
The compact admissible range and the chart bounds give uniform
ellipticity of $(A_h^{ij})$. The $C^{3,\alpha}$ chart bounds,
$\beta<\alpha$, and the uniform $C^\beta$ bound for $J_s$ give
\[
\|A_h\|_{C^\beta(B_{3r/4}^+)}
+\|B_h\|_{C^\beta(B_{3r/4}^+)}
+\|F_h\|_{C^\beta(B_{3r/4}^+)}
\le C.
\]
Since $w_h$ vanishes on the flat boundary and its $L^\infty$ norm
is bounded, boundary Schauder estimates give
$\|w_h\|_{C^{2,\beta}(\overline{B_{r/2}^+})}\le C$ independently
of $h$. Passing to the limit bounds $v_a$ in
$C^{2,\beta}(\overline{B_{r/2}^+})$ for every $a<n$. Thus all second
derivatives except $v_{nn}$ are controlled in $C^{1,\beta}$.

Uniform ellipticity gives $\mathcal G_{R_{nn}}\ge c>0$ on the
solution jets. The implicit function theorem applied to
$\mathcal G(y,Dv,D^2v)=0$ expresses $v_{nn}$ locally as a
$C^{1,\alpha}$ function of $y,Dv$ and the remaining second
derivatives. The chart bounds, the compact admissible range and the
uniform lower bound for $\mathcal G_{R_{nn}}$ control these local
expressions, so the estimates for the other second derivatives
give a uniform $C^{1,\beta}$ bound for $v_{nn}$ on the smaller
half-ball. Returning to the original coordinates and combining
the boundary and interior estimates yields
$\|u\|_{C^{3,\beta}(\overline\Omega)}\le C$. We take
$\alpha_0=\beta$.
\end{proof}

For the stability argument, fix the parameters
$n,\alpha,r_*,D_*,K_\Omega,L_*$ in Theorem~\ref{thm:main2} and take
$\alpha_0$ and $K_0$ from Lemma~\ref{lem:regularity-from-laplacian}.
We next transfer the uniform bounds to the normalized solutions
and domains.

\begin{lemma}\label{lem:normalization-bounds}
Under the assumptions of Theorem~\ref{thm:main2}, there is an
$r_b=r_b(r_*,K_\Omega)>0$ such that the following hold.
\begin{enumerate}[label=\textup{(\roman*)}, leftmargin=2em]
\item With $M=\max\{1,(n-1)L_*\}$ and $m=M^{-(n-1)}$, we have
\[
mI\le B[u]\le MI \quad\text{on }\overline\Omega,
\qquad r_b\le R_\Omega\le D_*.
\]

\item The normalized domain $\widetilde\Omega$ has volume $|B_1|$
and centroid zero, and $\widetilde u$ satisfies
$\det B[\widetilde u]=1$ in $\widetilde\Omega$. With
$\widetilde\delta_\infty
=\inf_{c\in\mathbb R}\|\widetilde g-c\|_{L^\infty(\partial\widetilde\Omega)}$,
we have
\[
\widetilde\delta_\infty=R_\Omega^{-1}\delta_\infty,
\qquad
[\widetilde g]_{\operatorname{Lip}(\partial\widetilde\Omega)}
=[g]_{\operatorname{Lip}(\partial\Omega)}=\delta.
\]

\item There is a constant $\widetilde K_0$, depending only on the
fixed parameters, such that
\[
\|\widetilde u\|_{C^{3,\alpha_0}(\overline{\widetilde\Omega})}
\le \widetilde K_0,
\qquad
\widetilde g\ge\frac{r_b}{(n-1)D_*}>0
\quad\text{on }\partial\widetilde\Omega.
\]
The domains $\widetilde\Omega$ have a common positive two-sided
tubular radius and a common positive chart radius, with uniformly
bounded $C^{3,\alpha}$ graph norms.
\end{enumerate}
\end{lemma}

\begin{proof}
By Lemma~\ref{lem:B-bound} and
\eqref{eq:uniform-laplacian-stability}, the eigenvalues of $B[u]$
are positive, have sum at most $M$, and have product one.
Thus they lie in $[m,M]$. Moreover,
\[
(n-1)\Delta u=\operatorname{tr}B[u]\ge n,
\]
so that $u<0$ in $\Omega$ by the maximum principle.
The tubular neighborhood hypothesis gives an interior ball
$B_{r_b}(c)\subset\Omega$ at each $p\in\partial\Omega$, with
$c=p-r_b\nu(p)$ and, for example, $r_b=r_*/2$.
The interior ball and the diameter bound give
$r_b\le R_\Omega\le D_*$, proving (i).

For $x=\bar x+R_\Omega y$, the normalization gives
$D_y^2\widetilde u(y)=D_x^2u(x)$ and
$\widetilde g(y)=R_\Omega^{-1}g(x)$. The volume and centroid
identities follow by changing variables. Since boundary distances
are also divided by $R_\Omega$, the Lipschitz seminorm is invariant,
and the infimum over constants gives the formula for
$\widetilde\delta_\infty$ in (ii).

For (iii), fix $p\in\partial\Omega$ and use the interior ball
$B_{r_b}(c)$ at $p$. On this ball set
$q(x)=(|x-c|^2-r_b^2)/(2(n-1))$. Then
$\Delta(u-q)\ge0$ in the ball and $u\le q=0$ on its boundary.
Consequently $u\le q$ in the ball. Evaluating at
$p-t\nu(p)$ and dividing by $t>0$ gives, as $t\rightarrow0$,
$g(p)\ge r_b/(n-1)$. Together with (i) and (ii), this gives the
lower bound for $\widetilde g$. The estimates
\[
D_y^j\widetilde u(y)=R_\Omega^{j-2}D_x^ju(x)
\quad (0\le j\le3),
\qquad
[D^3\widetilde u]_{C^{\alpha_0}(\overline{\widetilde\Omega})}
=R_\Omega^{1+\alpha_0}
[D^3u]_{C^{\alpha_0}(\overline\Omega)}
\]
give the required solution bound by
\eqref{eq:derived-C3alpha-bound} and (i).

Under the same change of variables, the tubular and chart radii
are divided by $R_\Omega$. In the rescaled coordinates the
boundary graph is $R_\Omega^{-1}\varphi_p(R_\Omega y')$.
Thus we may restrict the rescaled charts to the common radius
$r_{\mathrm{chart}}/D_*$, and the $C^{3,\alpha}$ bounds for
these graphs follow from (i). The two-sided tubular radius is
at least $r_*/D_*$. Also, $|x-\bar x|\le D_*$ on $\Omega$ by the
definition of the centroid. Hence $\widetilde\Omega$ lies in a
fixed ball of radius $D_*/r_b$.
\end{proof}

\section{Proof of the rigidity theorem}
\label{sec:rigidity}

The symmetry assertion in Theorem~\ref{thm:main1} follows from the
general result of Silvestre and Sirakov
\cite[Theorem~1.1]{SilvestreSirakov2015} once the operator is extended
to a globally uniformly elliptic one. By Lemma~\ref{lem:B-bound} and
Theorem~\ref{thm:B-uniform}, fix $0<m<M$ such that
$mI\le B[u]\le MI$ on $\overline\Omega$. Extend $\log s$ outside
$[m,M]$ by the tangent lines at the endpoints. The resulting function
$\psi\in C^1(\mathbb R)$ satisfies $1/M\le\psi'\le1/m$. Define
$G_e(A)=\operatorname{tr}\psi(T(A))$ for $A\in\operatorname{Sym}(n)$.
It is orthogonally invariant and, by the spectral differentiation
formula \cite[Theorem~1.1]{Lewis1996},
$DG_e(A)[P]=\operatorname{tr}\bigl(\psi'(T(A))T(P)\bigr)$.
Since $T(P)\ge0$ and $\operatorname{tr}T(P)=(n-1)\operatorname{tr}P$
for $P\ge0$, we have
\[
\frac{n-1}{M}\operatorname{tr}P
\le DG_e(A)[P]
\le\frac{n-1}{m}\operatorname{tr}P.
\]
Thus $G_e$ is continuously differentiable and globally uniformly
elliptic. Set $v=-u$ and $\mathcal F(A)=-G_e(-A)+G_e(0)$. Because
$G_e(D^2u)=\log\det B[u]=0$, we have $\mathcal F(0)=0$ and
$\mathcal F(D^2v)-G_e(0)=0$ in $\Omega$. By
Theorem~\ref{thm:C0-estimate}, $v>0$ in $\Omega$, and the boundary
conditions give $v=0$ and $|Dv|=g$ on $\partial\Omega$. Hence
\cite[Theorem~1.1]{SilvestreSirakov2015} gives that $\Omega$ is a ball
and $u$ is radial.

We also give a direct moving-plane proof on the admissible cone. At
orthogonal contact we use the following corner lemma.

\begin{lemma}[Lemma 2 in \cite{Serrin1971}]\label{lem:corner}
Let $D^*$ have $C^2$ boundary near $Q\in\partial D^*$, and let $T$ be
a hyperplane through $Q$ containing the normal to $\partial D^*$ at
$Q$. Let $D$ be the component of $D^*$ on one side of $T$ adjacent
to $Q$. Suppose that $w\in C^2(\overline D)$ satisfies
\[
Lw:=a^{ij}(x)w_{ij}+b^i(x)w_i\le0\quad\text{in }D,
\]
where the coefficients are bounded and $(a^{ij})$ is uniformly
positive definite. Assume that some constant $K>0$ satisfies
\begin{equation}\label{eq:corner-mixed-condition}
|a^{ij}(x)\xi_i\eta_j|\le K\bigl(|\xi\cdot\eta|+|\xi|d\bigr)
\qquad(x\in D,\ \xi\in\mathbb R^n),
\end{equation}
where $\eta$ is a unit normal to $T$ and $d=\operatorname{dist}(x,T)$.
If $w\ge0$ in $D$ and $w(Q)=0$, then either $w\equiv0$ in $D$ or,
for every direction $s$ entering $D$ non-tangentially at $Q$,
\[
\partial_s w(Q)>0\qquad\text{or}\qquad\partial_{ss}w(Q)>0.
\]
\end{lemma}

Following Silvestre and Sirakov
\cite[Section~5, Eq.~(5.2) and Remark~5.1]{SilvestreSirakov2015},
we use reflection invariance to verify
\eqref{eq:corner-mixed-condition}. For an earlier argument for the
Monge-Amp\`ere equation in an exterior domain, see Reichel
\cite[Appendix~1, pp.~632--633]{Reichel1996}.

\begin{proof}[Proof of Theorem~\ref{thm:main1}]
Write $\rho:=g>0$. Fix a unit direction and move a hyperplane
perpendicular to it from a position $T_0$ outside $\Omega$ into the
domain. Once the plane enters $\Omega$, let $\Sigma(T)$ be the cap
cut off on the side from which the plane approaches and let
$\Sigma'(T)$ be its reflection across $T$. For planes close to the
first contact, smoothness of the boundary gives
\[
\Sigma'(T)\subset\Omega.
\]
Continue moving the plane while this inclusion holds, and denote
the limiting plane by $T^0$. At this position either the reflected
cap is internally tangent to $\partial\Omega$ at a point
$P\notin T^0$, or $T^0$ meets $\partial\Omega$ orthogonally at a
point $Q$. We show in both cases that $T^0$ is a symmetry plane.

\medskip
\noindent\textbf{The reflected equation.}
For a position $T$ with $\Sigma'(T)\subset\Omega$, choose coordinates
in which $T=\{x_1=0\}$. Set $\mathcal R=\operatorname{diag}(-1,1,\ldots,1)$
and write $x^*=\mathcal R x=(-x_1,x_2,\ldots,x_n)$. The reflected
function $v(x)=u(x^*)$ satisfies
\[
B[v](x)=\mathcal R^T B[u](x^*)\mathcal R.
\]
Thus $mI\le B[v](x)\le MI$ and $\det B[v](x)=1$ wherever
$x^*\in\overline\Omega$. To compare the two solutions, set
\[
\omega=v-u,\qquad u_t=(1-t)u+tv,\qquad 0\le t\le1.
\]
The linearity of $B$ gives $B[u_t]=(1-t)B[u]+tB[v]$, so
\begin{equation}\label{eq:Bt-global}
mI\le B[u_t]\le MI,\qquad 0\le t\le1.
\end{equation}
In particular, the segment of Hessians remains in the admissible
cone. With $F$ as in Subsection~\ref{subsec:notation}, we have
\[
0=F(D^2v)-F(D^2u)
=\int_0^1 F^{ij}(D^2u_t)\,\omega_{ij}\,dt.
\]
Consequently, in $\Sigma'(T)$,
\begin{equation}\label{eq:omega-linear}
a^{ij}(x)\omega_{ij}=0,\qquad
a^{ij}(x)=\int_0^1F^{ij}(D^2u_t(x))\,dt.
\end{equation}
By \eqref{eq:Bt-global}, the eigenvalues $\mu_i^t$ of $B[u_t]$ lie
in $[m,M]$, and hence $m\le(\det B[u_t])^{1/n}\le M$.
It follows from \eqref{eq:Fij} that
\[
\frac{(n-1)m}{nM}\le\lambda_i\bigl(F^{ij}(D^2u_t)\bigr)
\le\frac{(n-1)M}{nm}.
\]
Integrating in $t$ gives
\begin{equation}\label{eq:aij-uniform}
\lambda_0|\xi|^2\le a^{ij}(x)\xi_i\xi_j\le\Lambda_0|\xi|^2,
\qquad \xi\in\mathbb R^n,
\end{equation}
where $\lambda_0=(n-1)m/(nM)>0$ and $\Lambda_0=(n-1)M/(nm)<\infty$
are independent of the plane.

At $T^0$, we have $\omega=0$ on the flat part of
$\partial\Sigma'(T^0)$. On the remaining part, $x^*\in\partial\Omega$,
so $v=0$ and $u\le0$. The maximum principle applied to
\eqref{eq:omega-linear} therefore gives
\[
\omega\ge0\qquad\text{in }\Sigma'(T^0).
\]

\medskip
\noindent\textbf{Case 1. Internal tangency.}
Let $P\notin T^0$ be a point of internal tangency and let
$P^*=\mathcal RP$, where $\mathcal R$ is the reflection across $T^0$.
Then $\omega(P)=0$. At $P$, the outward normals to the reflected
boundary and to $\partial\Omega$ agree, so
$\mathcal R\nu(P^*)=\nu(P)$. The constant Neumann datum gives
\[
Du(P)=\rho\nu(P),
\qquad
Dv(P)=\rho\mathcal R\nu(P^*)=\rho\nu(P),
\]
and hence $D\omega(P)=0$. Let $A_0$ be the component of
$\Sigma'(T^0)$ adjacent to $P$. If $\omega$ were nonzero on $A_0$,
the strong maximum principle and the Hopf boundary point lemma
would give a strictly positive inward derivative at $P$, contradicting
$D\omega(P)=0$. Thus $\omega\equiv0$ on $A_0$.

\medskip
\noindent\textbf{Case 2. Orthogonal contact.}
Choose coordinates such that $Q=0$, $T^0=\{x_1=0\}$,
$\nu(Q)=e_n$, and the reflected cap lies in $\{x_1>0\}$. We first
verify the mixed-coefficient condition near $Q$. Extend $u$ locally
to $\widetilde u\in C^{2,1}(B_r(Q))$, using the $C^{2,1}$ regularity
of the boundary. Since $B[u](Q)>0$, we may choose $r$ so that
$B[\widetilde u]>0$ throughout $B_r(Q)$. This ball is invariant under
the reflection $\mathcal R$ across $T^0$. Set
\[
\widetilde u_t=(1-t)\widetilde u+t\widetilde u\circ\mathcal R,
\qquad
\widetilde a^{ij}(x)=\int_0^1 F^{ij}(D^2\widetilde u_t(x))\,dt.
\]
These coefficients agree with $a^{ij}$ on the reflected cap within
the ball. Let $x_T$ be the orthogonal projection of $x$ onto $T^0$.
Orthogonal invariance gives
\[
F^{ij}(\mathcal R^TA\mathcal R)
=\mathcal R_{ik}\mathcal R_{j\ell}F^{k\ell}(A).
\]
Since $x_T$ is fixed by reflection,
$D^2\widetilde u_{1-t}(x_T)=\mathcal R^TD^2\widetilde u_t(x_T)\mathcal R$.
In particular,
\[
F^{1j}(D^2\widetilde u_{1-t}(x_T))
=-F^{1j}(D^2\widetilde u_t(x_T)),\qquad j=2,\ldots,n.
\]
Changing variables $t\mapsto1-t$ in the definition of
$\widetilde a^{ij}$ yields
\[
\widetilde a^{1j}(x_T)=0,\qquad j=2,\ldots,n.
\]
The $C^{2,1}$ extension and the positivity of $B[\widetilde u_t]$
give Lipschitz bounds for $\widetilde a^{ij}$ on $B_{r/2}(Q)$, after
decreasing $r$ if necessary. Thus, for
$x\in\Sigma'(T^0)\cap B_{r/2}(Q)$,
\[
|\widetilde a^{1j}(x)|
=|\widetilde a^{1j}(x)-\widetilde a^{1j}(x_T)|
\le C|x-x_T|=C\operatorname{dist}(x,T^0),
\qquad j=2,\ldots,n.
\]
With $\eta=e_1$ and $d=\operatorname{dist}(x,T^0)$, we obtain
\[
|a^{ij}(x)\xi_i\eta_j|
\le C|\xi_1|+C|\xi|d
\le C\bigl(|\xi\cdot\eta|+|\xi|d\bigr).
\]
This proves \eqref{eq:corner-mixed-condition} near $Q$.

We next compute the directional derivatives at the corner. Write
the boundary locally as $x_n=\varphi(\widetilde x)$, with
$\widetilde x=(x_1,\ldots,x_{n-1})$, $\varphi(0)=0$, and
$D\varphi(0)=0$. The outward normal is
$(-D\varphi,1)/\sqrt{1+|D\varphi|^2}$. The boundary conditions yield
\[
u(\widetilde x,\varphi(\widetilde x))=0,\qquad
u_n(\widetilde x,\varphi(\widetilde x))
=\frac{\rho}{\sqrt{1+|D\varphi(\widetilde x)|^2}}.
\]
Differentiating in $x_1$ at $\widetilde x=0$ gives
$u_1(Q)=u_{1n}(Q)=0$. The function
$\widetilde\omega=\widetilde u\circ\mathcal R-\widetilde u$
agrees with $\omega$ on the reflected cap and is odd in $x_1$.
Using $\omega_1(Q)=-2u_1(Q)$ and $\omega_{1n}(Q)=-2u_{1n}(Q)$,
we find
\[
\omega(Q)=\omega_1(Q)=\omega_n(Q)=\omega_{11}(Q)
=\omega_{1n}(Q)=\omega_{nn}(Q)=0.
\]
Set $s=(e_1-e_n)/\sqrt2$. The cap is given near $Q$ by $x_1>0$
and $x_n<\varphi(-x_1,x'')$, where $x''=(x_2,\ldots,x_{n-1})$.
Since $\varphi(-t/\sqrt2,0)=O(t^2)$ as $t\rightarrow0$, the ray
$ts$ enters the corner non-tangentially. Along this direction,
\[
\partial_s\omega(Q)=\frac{\omega_1(Q)-\omega_n(Q)}{\sqrt2}=0,
\qquad
\partial_{ss}\omega(Q)
=\frac{\omega_{11}(Q)-2\omega_{1n}(Q)+\omega_{nn}(Q)}{2}=0.
\]

To apply Lemma~\ref{lem:corner}, set $D^*=\mathcal R(\Omega)$.
Its outward normal at $Q$ is $\mathcal R\nu(Q)=e_n$, which lies
in $T^0$. Since
\[
D^*\cap\{x_1>0\}
=\mathcal R(\Omega\cap\{x_1<0\})=\Sigma'(T^0),
\]
the component $A_0$ of this set adjacent to $Q$ lies in the
reflected cap. To localize the lemma, replace $D^*$ by
$D^*\cap B_{r/2}(Q)$ and let $D$ be the component on the positive
side of $T^0$ adjacent to $Q$. The truncated reflected domain has
$C^2$ boundary near $Q$. Estimates \eqref{eq:aij-uniform} and
\eqref{eq:corner-mixed-condition} hold in $D$. Since $\omega\ge0$, $\omega(Q)=0$, and both directional
derivatives vanish, the lemma gives $\omega\equiv0$ in $D$.
The strong maximum principle for \eqref{eq:omega-linear} extends
this identity to the whole component $A_0$.

\medskip
\noindent\textbf{From local to global symmetry.}
In either contact configuration, $\omega\equiv0$ on a component
$A_0$ of the reflected cap. Let $H^+$ be the half-space on the
original cap side of $T^0$, and $H^-$ the opposite half-space. Thus
in the coordinates of Case~2 we have $H^+=\{x_1<0\}$ and
$H^-=\{x_1>0\}$. Set
$A=\mathcal R(\Omega\cap H^+)=\Sigma'(T^0)\subset\Omega\cap H^-$
and $U_0=\mathcal R(A_0)$. Reflection maps $A$ onto
$\Omega\cap H^+$, so $U_0$ is a component of $\Omega\cap H^+$.

We claim that $\partial A_0\cap\Omega\subset T^0$. If
$x\in\partial A_0\cap\Omega$ and $x\notin T^0$, then
$x^*\in\partial U_0\cap H^+$. Were $x^*$ in $\Omega$, relative
closedness of $U_0$ in $\Omega\cap H^+$ would give $x^*\in U_0$
and hence $x\in A_0$, a contradiction. Thus $x^*\in\partial\Omega$.
Since $\omega=0$ on $A_0$, continuity gives $u(x)=u(x^*)=0$,
contradicting $u<0$ in $\Omega$. This proves the claim. In
particular, $A_0$ is open and relatively closed in
$\Omega\cap H^-$, so it is a component of that set. Denote it
by $C_0=A_0=\mathcal R(U_0)$.

Set $\Gamma_0=\Omega\cap T^0\cap\overline{U_0}$ and
$G=U_0\cup C_0\cup\Gamma_0$. Reflection fixes $T^0$, so
$\Gamma_0=\Omega\cap T^0\cap\overline{C_0}$. If $z\in\Gamma_0$,
choose a ball $B_\varepsilon(z)\subset\Omega$. The half-ball
$B_\varepsilon(z)\cap H^+$ meets $U_0$ and, by connectedness,
is contained in $U_0$. Its reflection lies in $C_0$, and the disk
$B_\varepsilon(z)\cap T^0$ lies in $\Gamma_0$ by taking limits
from $H^+$. Hence $G$ is relatively open in $\Omega$. It is also
relatively closed. Limit points on either open side belong to
the corresponding component by relative closedness. A limit
point in $\Omega\cap T^0$ lies in $\overline{U_0}$ or
$\overline{C_0}$ and hence belongs to $\Gamma_0$.
Connectedness of $\Omega$ now gives $G=\Omega$. Therefore the
two half-domains are $U_0$ and $C_0=\mathcal R(U_0)$, and $A=A_0$.
It follows that $\Omega$ and $u$ are invariant under reflection
across $T^0$.

\medskip
\noindent\textbf{The radial profile.}
The initial direction was arbitrary, so $\Omega$ and $u$ are
symmetric across a hyperplane perpendicular to each direction.
Every such plane contains the centroid $x_0$ of $\Omega$. Thus
$\Omega$ is rotationally symmetric about $x_0$ and $u$ is radial.
Connectedness makes the set of radial distances
$I=\{|x-x_0|:x\in\Omega\}$ an interval. The $C^2$ boundary
excludes a punctured ball, since its center would be an isolated
boundary point. On an annulus, positivity of the radial eigenvalue
of $B[u]$ would give $u_r(r)>0$, which is incompatible with the
zero value on both boundary components. Hence $\Omega=B_R(x_0)$.

For $r=|x-x_0|>0$, the eigenvalues of $B[u]$ are
$(n-1)u'(r)/r$ and $u''(r)+(n-2)u'(r)/r$, with the latter of
multiplicity $n-1$. The radial equation is therefore
\[
\frac{(n-1)u'}r\left(u''+\frac{n-2}{r}u'\right)^{n-1}=1.
\]
Set $q(r)=(n-1)u'(r)/r>0$ and $y(r)=q(r)^{n/(n-1)}$.
The equation becomes $y(r)+ry'(r)/n=1$, so $y(r)=1+Cr^{-n}$.
Regularity at the center gives $C=0$. Thus $q(r)=1$ and
$u'(r)=r/(n-1)$. Integrating from $r$ to $R$ and using $u(R)=0$
gives $u(r)=(r^2-R^2)/(2(n-1))$. The Neumann condition then gives
$g=u_r(R)=R/(n-1)$, or $R=(n-1)g$.
\end{proof}

\section{Local stability and proofs of the quantitative results}
\label{sec:local-stability}

We first use geometric compactness and rigidity to reduce the
small-defect case to a perturbation of the unit ball. We then derive
projected Robin estimates for the linearized problem and apply them
to the nonlinear perturbation. This gives Theorems~\ref{thm:main2}
and~\ref{thm:solution-boundary-stability} and
Corollaries~\ref{cor:Lp-defect-stability} and~\ref{cor:Lipschitz-stability}.

\subsection{Geometric compactness and qualitative closeness to the unit ball}
\label{subsec:compactness-sphere}
\label{subsec:geometric-compactness}

We use the geometric bounds in Lemma~\ref{lem:normalization-bounds}
to pass to a limit on a fixed domain. The following lemma gives the
convergence of the boundaries and the maps needed to pull back the
solutions.

\begin{lemma}\label{lem:geometric-compactness}
Fix $0<\beta<\alpha<1$. Let $\{D_k\}$ be a sequence of nonempty,
bounded, connected $C^{3,\alpha}$ domains contained in a fixed ball.
Suppose that the boundaries have the local graph representations
of Theorem~\ref{thm:main2}, with a chart radius
$r_{\mathrm{chart}}>0$ common to every $k$ and a uniform
$C^{3,\alpha}$ bound $K_\Omega$. Assume also that they have
two-sided tubular neighborhoods of a common radius $r_*>0$.
Then, along a subsequence, there is a nonempty bounded connected
$C^{3,\alpha}$ domain $D_\infty$ such that
\[
\begin{gathered}
d_H(\overline{D_k},\overline{D_\infty})
+d_H(\partial D_k,\partial D_\infty)\longrightarrow0,\qquad
\partial D_k\longrightarrow\partial D_\infty
\quad\text{in } C^{3,\beta}.
\end{gathered}
\]
There are $C^{3,\alpha}$ diffeomorphisms
$\Psi_k:\overline{D_\infty}\to\overline{D_k}$ such that
\[
\sup_k\|\Psi_k\|_{C^{3,\alpha}(\overline{D_\infty})}<\infty,
\qquad
\Psi_k\longrightarrow\operatorname{Id}
\quad\text{in }C^{3,\beta}(\overline{D_\infty}).
\]
If $\sup_k\|v_k\|_{C^{3,\alpha}(\overline{D_k})}<\infty$, then,
along a further subsequence, $v_k\circ\Psi_k\to v_\infty$
in $C^{3,\beta}(\overline{D_\infty})$ for some
$v_\infty\in C^{3,\alpha}(\overline{D_\infty})$.
\end{lemma}

\begin{proof}
Let $\nu_k$ denote the outward unit normal to $\partial D_k$ and set
\[
d_k(x)=\operatorname{dist}(x,\overline{D_k})
-\operatorname{dist}(x,\mathbb R^n\setminus D_k).
\]
The signed distances $d_k$ are $1$-Lipschitz and uniformly
bounded on compact sets. Along a subsequence, they converge locally
uniformly to $d_\infty$. Set $\Gamma=\{d_\infty=0\}$ and
$D_\infty=\{d_\infty<0\}$. Since
$|d_k(x)|=\operatorname{dist}(x,\partial D_k)$ and the boundaries lie
in a fixed ball, $\Gamma$ is nonempty and compact. Uniform convergence
on this ball gives $d_H(\partial D_k,\Gamma)\to0$. Indeed, on $\Gamma$
the distances to $\partial D_k$ tend uniformly to zero, and any
limit point of a sequence from $\partial D_k$ belongs to $\Gamma$.

For every $p\in\partial D_k$ and $0<s<r_*$, the two-sided
tubular neighborhood gives tangent balls
\[
B_s(p-s\nu_k(p))\subset D_k, \qquad
B_s(p+s\nu_k(p))\subset\mathbb R^n\setminus\overline{D_k}.
\]
For a fixed $s$, a subsequence of the centers of such interior
balls converges to a center $c$. Local uniform convergence of
$d_k$ then gives $d_\infty(x)\le |x-c|-s<0$ in $B_s(c)$.
In particular, $D_\infty$ is nonempty. The two tangent balls
also give, after letting $s\rightarrow r_*$,
\[
|\nu_k(p)\cdot(q-p)|\le\frac{|q-p|^2}{2r_*},
\qquad p,q\in\partial D_k.
\]

The tangent-ball inequality rules out multiple sheets in a
cylinder of uniform size. At each boundary point choose graph
coordinates with the last axis along the outward normal at the
center. Since $D\varphi(0)=0$ and the $C^{3,\alpha}$ bounds are
uniform, we can fix $a>0$ such that $a<r_{\mathrm{chart}}$,
$2a<r_*$, and $|D\varphi|\le1/2$ and $|\varphi|\le a/2$
on $B'_a$. For a boundary point $q$ in $B'_a\times(-a,a)$, take
$p$ on the graph with the same horizontal coordinates. The vector
$q-p$ is vertical, so $|\nu_k(p)\cdot(q-p)|\ge |q-p|/2$.
The tangent-ball inequality and $|q-p|<2a<r_*$ give $q=p$.
The graph therefore exhausts the boundary in the cylinder. The
outward orientation at its center fixes the region below it as
the portion of $D_k$ in the cylinder.

To identify the limit near a point of $\Gamma$, choose boundary
points tending to it and extract a subsequence along which their
orthonormal frames converge. On smaller cylinders the implicit
function theorem gives graphs in the limiting frame. These graphs
converge in $C^{3,\beta}$ and have uniform $C^{3,\alpha}$ bounds.
Hausdorff convergence and the single-sheet property identify
$\Gamma$ locally with the limiting graph. The signs of $d_k$ on
either side locate $D_\infty$ on the lower side of that graph.
A finite cover and a common subsequence yield convergence in all
these charts. Thus $\Gamma=\partial D_\infty$, and the uniform
graph bounds give a $C^{3,\alpha}$ boundary. Writing $\nu_\infty$
for its outward unit normal, we can pass to the limit in the
tangent-ball inequality to obtain
\begin{equation}\label{eq:limit-tangent-ball}
|\nu_\infty(p)\cdot(q-p)|
\le\frac{|q-p|^2}{2r_*},
\qquad p,q\in\partial D_\infty.
\end{equation}
Local uniform convergence of the distances puts all limit points
of $\overline{D_k}$ in $\{d_\infty\le0\}=\overline{D_\infty}$.
Every point of $D_\infty$ belongs to $D_k$ for large $k$, and every
point of $\partial D_\infty$ is approached by points of $\partial D_k$.
Together with the fixed containing ball, this gives Hausdorff
convergence of the closures.

To construct the pullback maps, choose a smooth vector field $V$
near $\partial D_\infty$ with
$V(p)\cdot\nu_\infty(p)\ge1/2$ on $\partial D_\infty$. The map
$\mathcal F(p,t)=p+tV(p)$ has invertible differential at $t=0$.
By compactness, it defines $C^{3,\alpha}$ coordinates on
$\partial D_\infty\times(-2\eta,2\eta)$ for some $\eta>0$.
Indeed, if injectivity failed for arbitrarily small $\eta$, the
base points of two distinct pairs with the same image would converge
along a subsequence to the same point of $\partial D_\infty$. This
would contradict local injectivity at that point.
Write $U=\mathcal F(\partial D_\infty\times(-\eta,\eta))$.
Within $U$, the domain $D_\infty$ corresponds to $t<0$.

For large $k$, the values of $d_k$ at $\mathcal F(p,-\eta/2)$
and $\mathcal F(p,\eta/2)$ have opposite signs, uniformly in $p$.
Thus each transverse segment meets $\partial D_k$. By Hausdorff
convergence, $\partial D_k$ lies in $U$ and its transverse
coordinates tend uniformly to zero. If two points on the same
segment belong to $\partial D_k$, write them as
$q_k=\mathcal F(p,t_k)$ and $r_k=\mathcal F(p,s_k)$. The $C^1$
graph convergence gives $\nu_k(q_k)\cdot V(p)\ge1/4$ for large
$k$. The tangent-ball inequality yields
\[
\frac14|s_k-t_k|
\le |\nu_k(q_k)\cdot(r_k-q_k)|
\le\frac{|s_k-t_k|^2|V(p)|^2}{2r_*}.
\]
Thus $s_k=t_k$ for sufficiently large $k$. We may therefore
write $\partial D_k=\{\mathcal F(p,a_k(p)):p\in\partial D_\infty\}$.
The implicit function theorem in the boundary charts and the
uniform transversality give
\[
a_k\longrightarrow0\quad\text{in }C^{3,\beta}(\partial D_\infty),
\qquad
\sup_k\|a_k\|_{C^{3,\alpha}(\partial D_\infty)}<\infty.
\]
In these coordinates $D_k\cap U$ corresponds to $t<a_k(p)$.

Choose $\psi\in C_c^\infty((-\eta,\eta))$ equal to one near zero
and set
\[
\Psi_k(x)=
\begin{cases}
\mathcal F\bigl(p,t+\psi(t)a_k(p)\bigr),
 & x=\mathcal F(p,t)\in U,\\
x, & x\notin U.
\end{cases}
\]
For large $k$, $1+\psi'(t)a_k(p)>0$, so the change in each
fiber is a diffeomorphism sending $0$ to $a_k(p)$. Hence
$\Psi_k$ maps $D_\infty\cap U$ onto $D_k\cap U$. Outside $U$,
the domains agree for large $k$. Indeed, $|d_\infty|$ has a
positive lower bound on the complement of $U$ in a closed ball
containing the domains, and $d_k\to d_\infty$ uniformly there.
Thus $\Psi_k(D_\infty)=D_k$, which gives connectedness of
$D_\infty$. The bounds and convergence for $\Psi_k$ follow from
those for $a_k$.

The uniform $C^{3,\alpha}$ bounds for $v_k$ and $\Psi_k$ give
uniform $C^{3,\alpha}$ bounds for $v_k\circ\Psi_k$ on
$\overline{D_\infty}$. Compactness in $C^{3,\beta}$ gives a
convergent subsequence. The $C^{3,\alpha}$ bound passes to
the limit.
\end{proof}

We apply geometric compactness to normalized solutions with
vanishing Neumann defect. Rigidity identifies the limiting pair
with $(B_1,u_0)$, which gives the $C^3$ smallness needed for
perturbation estimates.

\begin{lemma}\label{lem:compactness-sphere}
Assume the hypotheses of Theorem~\ref{thm:main2} and fix
$\eta>0$. There exists a constant
$\delta_{\infty,0}=\delta_{\infty,0}(n,\alpha,r_*,D_*,K_\Omega,L_*,\eta)>0$
such that, if $\delta_\infty<\delta_{\infty,0}$, then
\[
\partial\widetilde\Omega
=\{(1+h(\theta))\theta:\theta\in S\},
\]
the map $\Phi_h$ in \eqref{eq:graph-pullback-definitions} is a
diffeomorphism from $\overline{B_1}$ onto
$\overline{\widetilde\Omega}$, and
\begin{equation}\label{eq:C3-closeness}
\|h\|_{C^3(S)}+\|\zeta_h\|_{C^3(\overline{B_1})}<\eta.
\end{equation}
\end{lemma}

\begin{proof}
Suppose the conclusion fails for some $\eta_0>0$. Then there
is a sequence $(\Omega_k,u_k)$ satisfying the hypotheses of
Theorem~\ref{thm:main2} with $\delta_{\infty,k}\to0$ for which
the normalized pairs $(\widetilde\Omega_k,\widetilde u_k)$
fail the conclusion with $\eta=\eta_0$.

By Lemma~\ref{lem:normalization-bounds}(i) and (iii), the normalized
domains lie in a fixed ball, with common positive chart and tubular
radii and uniformly bounded $C^{3,\alpha}$ graph norms. The same
lemma supplies the uniform spectral bounds $mI\le B[u_k]\le MI$
and $\sup_k\|\widetilde u_k\|_{C^{3,\alpha_0}}\le C$. Fix
$0<\beta<\alpha_0$. Applying Lemma~\ref{lem:geometric-compactness}
with exponent $\alpha_0$, we obtain along a subsequence a bounded,
connected $C^{3,\alpha_0}$ domain $\widetilde\Omega_\infty$ and
diffeomorphisms
$\Psi_k:\overline{\widetilde\Omega_\infty}\to\overline{\widetilde\Omega_k}$
such that
\[
\Psi_k\longrightarrow\operatorname{Id}
\quad\text{and}\quad
\widetilde u_k\circ\Psi_k\longrightarrow u_\infty
\qquad\text{in }C^{3,\beta}(\overline{\widetilde\Omega_\infty}).
\]
The domain closures and boundaries also converge in Hausdorff
distance, and the boundary graphs converge in $C^{3,\beta}$.

Set $\widetilde g_k=(\widetilde u_k)_{\widetilde\nu_k}$.
By Lemma~\ref{lem:normalization-bounds}(ii),
\(
\operatorname{osc}_{\partial\widetilde\Omega_k}\widetilde g_k=2\widetilde\delta_{\infty,k}\longrightarrow0.
\)
The uniform upper bound and positive lower bound for
$\widetilde g_k$ in Lemma~\ref{lem:normalization-bounds}(iii)
allow us to pass to a subsequence and find a constant
$\rho_\infty>0$ such that
\(
\|\widetilde g_k-\rho_\infty\|_
{L^\infty(\partial\widetilde\Omega_k)}\longrightarrow0.
\)
Write
$U_k=\widetilde u_k\circ\Psi_k$. On
$\partial\widetilde\Omega_\infty$, the gradient and the outward
normal transform according to
\[
(D\widetilde u_k)\circ\Psi_k=D\Psi_k^{-T}DU_k,
\qquad
\widetilde\nu_k\circ\Psi_k=\frac{D\Psi_k^{-T}\nu_\infty}{|D\Psi_k^{-T}\nu_\infty|}.
\]
Thus $\widetilde g_k\circ\Psi_k$ converges uniformly to
$Du_\infty\cdot\nu_\infty$ on $\partial\widetilde\Omega_\infty$.
The second-derivative chain rule and the $C^3$ convergence of
$\Psi_k$ and $U_k$ also give
$(D^2\widetilde u_k)\circ\Psi_k\to D^2u_\infty$. Passing to the
limit in the equation and boundary conditions yields
\[
\begin{cases}
\det B[u_\infty]=1&\text{in }\widetilde\Omega_\infty,\\
u_\infty=0&\text{on }\partial\widetilde\Omega_\infty,\\
(u_\infty)_{\nu_\infty}=\rho_\infty
&\text{on }\partial\widetilde\Omega_\infty.
\end{cases}
\]
The two-sided bounds in Lemma~\ref{lem:normalization-bounds}(i)
also pass to the limit.

The volume and centroid are preserved under this convergence.
Since $\Psi_k\to\operatorname{Id}$ in
$C^{3,\beta}(\overline{\widetilde\Omega_\infty})$, the Jacobians $J_k(y):=|\det D\Psi_k(y)|$ satisfy $J_k\longrightarrow1$ uniformly on $\overline{\widetilde\Omega_\infty}$.

By the change-of-variables formula and the volume
normalization of $\widetilde\Omega_k$, we have
\[
\begin{aligned}
|B_1|=|\widetilde\Omega_k|=\int_{\widetilde\Omega_\infty}J_k(y)\,dy\longrightarrow
|\widetilde\Omega_\infty|.
\end{aligned}
\]
Thus $|\widetilde\Omega_\infty|=|B_1|$.

Similarly, using the centroid normalization,
\[
\begin{aligned}
0=\int_{\widetilde\Omega_k}x\,dx=\int_{\widetilde\Omega_\infty}
\Psi_k(y)J_k(y)\,dy\longrightarrow
\int_{\widetilde\Omega_\infty}y\,dy.
\end{aligned}
\]

The limit boundary and solution are $C^{3,\alpha_0}$, and
the limiting Neumann value $\rho_\infty$ is a positive constant.
Theorem~\ref{thm:main1} therefore gives a ball. Its volume and
centroid identify it as $B_1$. The radial formula in that theorem
gives
\[
\rho_\infty=\frac1{n-1},
\qquad
u_\infty=u_0
=\frac{|y|^2-1}{2(n-1)}.
\]
For large $k$, $\|\Psi_k-\operatorname{Id}\|_{C^0(\overline{B_1})}<1/4$.
Thus $\partial\widetilde\Omega_k=\Psi_k(S)$ lies in
$\{3/4<|x|<5/4\}$, and $\Psi_k(0)$ lies in
$\widetilde\Omega_k\cap B_{1/4}$. It follows that
$B_{1/2}\subset\widetilde\Omega_k$, since this ball is connected
and disjoint from the boundary.

The $C^1$ graph convergence to $S$ gives uniform convergence of the
outward normals to the radial direction, so
$\widetilde\nu_k(x)\cdot x/|x|\ge1/2$ on
$\partial\widetilde\Omega_k$ for large $k$. Each ray from the
origin meets the boundary, since it starts inside a bounded domain.
If $d_k$ denotes the signed distance to $\partial\widetilde\Omega_k$,
negative in the domain, then at an intersection $x=r\theta$,
$\left.\frac{d}{dr}d_k(r\theta)\right|_{r=|x|}
=\widetilde\nu_k(x)\cdot\theta\ge1/2$. Every crossing is
therefore from the interior to the exterior, so each ray meets
the boundary exactly once.

The radial projection is consequently a bijective local
diffeomorphism from $\partial\widetilde\Omega_k$ onto $S$.
The implicit function theorem gives
\[
\partial\widetilde\Omega_k
=\{(1+h_k(\theta))\theta:\theta\in S\},
\qquad
h_k\longrightarrow0
\quad\text{in }C^{3,\beta}(S),
\]
and the $C^{3,\alpha_0}$ norms of $h_k$ are uniformly bounded.
Each $h_k$ is $C^{3,\alpha}$ because the corresponding normalized
boundary is $C^{3,\alpha}$ and transverse to the radial direction.

For large $k$, the cutoff map $\Phi_{h_k}$ defined in
\eqref{eq:graph-pullback-definitions} is a diffeomorphism from
$\overline{B_1}$ onto $\overline{\widetilde\Omega_k}$ and
converges to $\operatorname{Id}$ in $C^{3,\beta}$.
Set
\(
T_k=\Psi_k^{-1}\circ\Phi_{h_k}.
\)
Then $T_k\to\operatorname{Id}$ in $C^3$, and hence
\[
\widetilde u_k\circ\Phi_{h_k}
=(\widetilde u_k\circ\Psi_k)\circ T_k
\longrightarrow u_0
\quad\text{in }C^3(\overline{B_1}).
\]
Since $u_0\circ\Phi_{h_k}\to u_0$ in $C^3$ as well, we obtain
\[
\zeta_{h_k}
=(\widetilde u_k-u_0)\circ\Phi_{h_k}
\longrightarrow0
\quad\text{in }C^3(\overline{B_1}),
\]
which contradicts the choice of the sequence.
\end{proof}

For Corollary~\ref{cor:Lp-defect-stability}, we also need to
reduce a small averaged $L^p$ defect to a small uniform defect.
This reduction is qualitative.

\begin{lemma}\label{lem:averaged-defect-smallness}
Under the assumptions of Theorem~\ref{thm:main2}, fix $n<p<\infty$.
For any $\varepsilon>0$, there exists a constant $\kappa_p(\varepsilon)>0$, depending only on the fixed parameters above, $p$, and $\varepsilon$, such that
\begin{equation*}
\mathcal D_p(g;\Omega)<\kappa_p(\varepsilon)
\quad\Longrightarrow\quad
\delta_\infty<\varepsilon.
\end{equation*}
\end{lemma}

\begin{proof}
Write $\widetilde\Omega=(\Omega-\bar x)/R_\Omega$ and
$\widetilde g(y)=R_\Omega^{-1}g(\bar x+R_\Omega y)$.
Under this change of variables, the boundary Jacobian cancels
the factor from the surface measure in the denominator of the
averaged norm. Thus
$\mathcal D_p(\widetilde g;\widetilde\Omega)
=R_\Omega^{-1}\mathcal D_p(g;\Omega)$.

If the conclusion failed for some $\varepsilon>0$, there would be
a sequence $(\Omega_k,u_k)$ with the fixed parameters above and
\[
\mathcal D_p(g_k;\Omega_k)\longrightarrow0,
\qquad
\delta_{\infty,k}\ge\varepsilon.
\]
By Lemma~\ref{lem:normalization-bounds}(i)--(iii), the normalized
domains lie in a fixed ball and have uniform boundary chart bounds
and a common positive tubular radius. Since the volume radii are
bounded below, $\mathcal D_p(\widetilde g_k;\widetilde\Omega_k)\to0$.
Fix $0<\beta<\alpha_0$. Applying
Lemma~\ref{lem:geometric-compactness} with exponent $\alpha_0$ and
using the solution bounds in Lemma~\ref{lem:normalization-bounds}(iii),
we obtain along a subsequence a limit domain
$\widetilde\Omega_\infty$ and diffeomorphisms
$\Psi_k:\overline{\widetilde\Omega_\infty}\to\overline{\widetilde\Omega_k}$
such that, in $C^{3,\beta}(\overline{\widetilde\Omega_\infty})$,
\[
\Psi_k\longrightarrow\operatorname{Id},
\qquad
\widetilde u_k\circ\Psi_k\longrightarrow u_\infty.
\]
By the gradient and normal transformation formulas used above,
\[
\widetilde g_k\circ\Psi_k
\longrightarrow
g_\infty:=(u_\infty)_{\nu_\infty}
\quad\text{uniformly on }
\partial\widetilde\Omega_\infty.
\]
The surface Jacobians $J_k$ of the boundary
restrictions of $\Psi_k$ converge uniformly to $1$.
In particular, the boundary areas converge.

Choose a minimizing constant $c_k$ for
$\mathcal D_p(\widetilde g_k;\widetilde\Omega_k)$. A minimizer
exists by continuity and coercivity, and can be taken in
\(
\left[
\min_{\partial\widetilde\Omega_k}\widetilde g_k,
\max_{\partial\widetilde\Omega_k}\widetilde g_k
\right].
\)
The uniform Neumann bounds give boundedness of $\{c_k\}$.
Passing to a further subsequence, let $c_k\to c_\infty$.
Changing variables on the boundary gives
\[
\begin{aligned}
\int_{\partial\widetilde\Omega_\infty}
|\widetilde g_k\circ\Psi_k-c_k|^p J_k\,dS
=|\partial\widetilde\Omega_k|\,
\mathcal D_p(\widetilde g_k;\widetilde\Omega_k)^p
\longrightarrow0.
\end{aligned}
\]
Passing to the limit yields
\(
\int_{\partial\widetilde\Omega_\infty}
|g_\infty-c_\infty|^p\,dS=0.
\)
Since $g_\infty$ is continuous,
$g_\infty\equiv c_\infty$.
Uniform convergence therefore gives
\(
\operatorname{osc}_{\partial\widetilde\Omega_k}
\widetilde g_k\longrightarrow0.
\)
By Lemma~\ref{lem:normalization-bounds}(i)--(ii),
\[
\delta_{\infty,k}
=\frac{R_{\Omega_k}}2\operatorname{osc}_{\partial\widetilde\Omega_k}\widetilde g_k\longrightarrow0,
\]
which contradicts $\delta_{\infty,k}\ge\varepsilon$.
\end{proof}

\subsection{Projected Robin estimates on the unit ball}
\label{subsec:Robin-tools}

We derive estimates for $\partial_r-1$ on $S$ with the constant
and degree-one modes treated separately. The weak and strong
estimates give the $W^{1,p}$ and $W^{2,p}$ bounds, respectively,
in Proposition~\ref{prop:local-stability}, proved in
Subsection~\ref{subsec:low-modes-completion}. The weak bound
also controls the radius gap.

Fix $n<p<\infty$, and set $p'=p/(p-1)$ and $\sigma=1-1/p$.
We use the Slobodeckij spaces on $S$ and define negative-order
spaces by duality. The trace and tangential differentiation maps
\[
W^{1,p}(B_1)\longrightarrow W^{\sigma,p}(S),\qquad
W^{1,p'}(B_1)\longrightarrow W^{1/p,p'}(S),\qquad
W^{\sigma,p}(S)\xrightarrow{\nabla_S} W^{-1/p,p}(S)
\]
are bounded, with the last space understood componentwise for
vector-valued distributions. Here
$W^{-1/p,p}(S)=\bigl(W^{1/p,p'}(S)\bigr)^*$.
By the difference-quotient norm, multiplication by
$\eta\in C^1(S)$ is bounded on $W^{\sigma,p}(S)$ and
$W^{1/p,p'}(S)$, hence also on $W^{-1/p,p}(S)$ by duality.
Since $\sigma>(n-1)/p$, $W^{\sigma,p}(S)$ is an algebra under
pointwise multiplication.

Let $\Pi_0$ and $\Pi_1$ be the projections onto the constants and
the degree-one spherical harmonics, respectively:
\[
\Pi_0 f=\frac1{|S|}\int_S f,\qquad
\Pi_1 f=\frac n{|S|}\sum_{i=1}^n\theta_i\int_S\theta_i f.
\]
Thus $\Pi_0+\Pi_1=I-\Pi_{\ge2}$, where $\Pi_{\ge2}$ is defined
in \eqref{eq:projection-definition}. For $Z\in W^{1,p}(B_1)$, set
\[
\mathcal M(Z)=\left|\int_S Z\right|
+\sum_{i=1}^n\left|\int_S\theta_i Z\right|.
\]
We take test functions from
\[
X_{p'}=\left\{\varphi\in W^{1,p'}(B_1):
\int_S\varphi=0,\quad \int_S\theta_i\varphi=0\quad (1\le i\le n)
\right\},
\]
and write
\[
a_0(Z,\varphi)=\int_{B_1}\nabla Z\cdot\nabla\varphi
-\int_S Z\varphi .
\]
Boundary integrals of functions on $B_1$ use their traces.
The restricted test space removes the constant and degree-one
modes of the data. The quantity $\mathcal M(Z)$ controls the
corresponding modes of the trace.

\begin{lemma}\label{lem:weak-projected-Robin}
There exists $C_p=C(n,p)>0$ such that every $Z\in W^{1,p}(B_1)$
satisfies
\begin{equation}\label{eq:weak-projected-Robin}
\|Z\|_{W^{1,p}(B_1)}
\le C_p\left(
\sup_{\substack{\varphi\in X_{p'}\\ \|\varphi\|_{W^{1,p'}(B_1)}\le1}}
|a_0(Z,\varphi)|+\mathcal M(Z)\right).
\end{equation}
\end{lemma}

\begin{proof}
Set $V_r=W^{1,r}(B_1)$ for $r\in\{p,p'\}$ and define
\[
j(Z,\varphi)=\int_{B_1}(\nabla Z\cdot\nabla\varphi+Z\varphi).
\]
By the Hahn--Banach theorem, each $\ell\in V_{p'}^*$ can be
represented by $f_0,\ldots,f_n\in L^p(B_1)$ with
\[
\ell(\varphi)=\int_{B_1}\left(f_0\varphi+\sum_{i=1}^n
f_i\partial_i\varphi\right),\qquad
\sum_{i=0}^n\|f_i\|_{L^p(B_1)}\le C\|\ell\|_{V_{p'}^*}.
\]
Apply \cite[Theorem~2.8(ii)]{DongKim2010} on the unit ball with
$a^{ij}=\delta_{ij}$, $a^i=b^i=0$, $c=-1$, $g_i=f_i$ and $f=-f_0$.
It gives a unique $Z\in V_p$ satisfying
$j(Z,\varphi)=\ell(\varphi)$ for every $\varphi\in V_{p'}$, with
$\|Z\|_{V_p}\le C_p\|\ell\|_{V_{p'}^*}$. Thus the operator
$J:V_p\to V_{p'}^*$ associated with $j$ is an isomorphism.

We add finite-rank terms to the Robin form to control the two
low modes. Set
\[
a_*(Z,\varphi)=a_0(Z,\varphi)
+2\int_S(\Pi_0Z)(\Pi_0\varphi)
+\int_S(\Pi_1Z)(\Pi_1\varphi).
\]
The embeddings $V_p\hookrightarrow L^p(B_1)$ and
$V_p\to L^p(S)$ are compact. Since $\Pi_0$ and $\Pi_1$ have
finite rank, the operator $T_*:V_p\to V_{p'}^*$ associated with $a_*$
is a compact perturbation of $J$ and is Fredholm of index zero.

To prove injectivity, take $Z\in\ker T_*$. We may use
$\varphi=Z$ as a test function, since
$V_p\hookrightarrow H^1(B_1)\hookrightarrow V_{p'}$. Write
$z=Z|_S$ and $Z=H_z+w$, where $H_z$ is harmonic with trace $z$
and $w\in H^1_0(B_1)$. Let $z_\ell$ be the degree-$\ell$ component
of $z$. Then $\int_{B_1}\nabla H_z\cdot\nabla w=0$ and
$\int_{B_1}|\nabla H_z|^2=\sum_{\ell\ge0}\ell\|z_\ell\|_{L^2(S)}^2$.
Orthogonality on $S$ gives
\[
0=a_*(Z,Z)
=\int_{B_1}|\nabla w|^2+\|z_0\|_{L^2(S)}^2
 +\|z_1\|_{L^2(S)}^2+\sum_{\ell\ge2}(\ell-1)\|z_\ell\|_{L^2(S)}^2.
\]
It follows that $Z=0$. Thus $T_*$ is invertible and
\[
\|Z\|_{V_p}\le C_p
\sup_{\|\varphi\|_{V_{p'}}\le1}|a_*(Z,\varphi)|.
\]

For $\varphi\in V_{p'}$, define
\[
P\varphi(y)=\frac1{|S|}\int_S\varphi
+\frac n{|S|}\sum_{i=1}^n y_i\int_S\theta_i\varphi .
\]
Then $\varphi-P\varphi\in X_{p'}$, with
$\|\varphi-P\varphi\|_{V_{p'}}\le C\|\varphi\|_{V_{p'}}$.
Integration by parts gives
$a_0(Z,1)=-\int_S Z$ and $a_0(Z,y_i)=0$. Consequently
$|a_0(Z,P\varphi)|$ and the finite-rank terms in $a_*(Z,\varphi)$
are bounded by $C\mathcal M(Z)\|\varphi\|_{V_{p'}}$.
Decomposing $\varphi=(\varphi-P\varphi)+P\varphi$ in the estimate
for $T_*^{-1}$ proves \eqref{eq:weak-projected-Robin}.
\end{proof}

For the strong estimate we again use the trace moments. The
divergence theorem and Green's identity control the low modes of
the Robin data by the interior equation and the mean trace.

\begin{lemma}\label{lem:projected-Robin}
There exists $C=C(n,p)>0$ such that every $Z\in W^{2,p}(B_1)$
satisfies
\[
\|Z\|_{W^{2,p}(B_1)}
\le C\left(
\|\Delta Z\|_{L^p(B_1)}
+\|\Pi_{\ge2}(\partial_r Z-Z|_S)\|_{W^{\sigma,p}(S)}
+\mathcal M(Z)\right).
\]
Here $\partial_r Z$ is the radial derivative on $S$.
\end{lemma}

\begin{proof}
Set $b=\partial_r Z-Z|_S$. The $W^{2,p}$ estimate for the
nonhomogeneous Neumann problem \cite{AgmonDouglisNirenberg1959}
gives
\[
\|Z\|_{W^{2,p}(B_1)}
\le C\left(\|\Delta Z\|_{L^p(B_1)}
+\|\partial_r Z\|_{W^{\sigma,p}(S)}+\|Z\|_{L^p(B_1)}\right).
\]
Substituting $\partial_r Z=b+Z|_S$ introduces the trace norm
$\|Z|_S\|_{W^{\sigma,p}(S)}$. The bounded trace from $W^{1,p}(B_1)$
and interpolation allow us to absorb this term into the left-hand
side, with a larger constant on $\|Z\|_{L^p(B_1)}$. This gives
\[
\|Z\|_{W^{2,p}(B_1)}
\le C\left(\|\Delta Z\|_{L^p(B_1)}
+\|b\|_{W^{\sigma,p}(S)}+\|Z\|_{L^p(B_1)}\right).
\]
The norm of $b$ is bounded by
\[
C\left(\|\Pi_{\ge2}b\|_{W^{\sigma,p}(S)}
+\left|\int_S b\right|+\sum_{i=1}^n\left|\int_S\theta_i b\right|\right).
\]
The two lower-degree parts are controlled through the identities
\[
\int_S b=\int_{B_1}\Delta Z-\int_S Z,\qquad
\int_S\theta_i b=\int_{B_1}y_i\Delta Z .
\]
These follow from the divergence theorem and Green's second
identity, so
\[
\|Z\|_{W^{2,p}(B_1)}
\le C\left(\|\Delta Z\|_{L^p(B_1)}
+\|\Pi_{\ge2}b\|_{W^{\sigma,p}(S)}
+\left|\int_S Z\right|+\|Z\|_{L^p(B_1)}\right).
\]

It remains to remove the $L^p$ term. If the asserted estimate
failed, there would be a sequence $Z_k\in W^{2,p}(B_1)$
with $\|Z_k\|_{W^{2,p}(B_1)}=1$ and
\[
\|\Delta Z_k\|_{L^p(B_1)}
+\|\Pi_{\ge2}(\partial_r Z_k-Z_k|_S)\|_{W^{\sigma,p}(S)}
+\mathcal M(Z_k)\longrightarrow0.
\]
After passing to a subsequence, $Z_k\rightharpoonup Z$ in
$W^{2,p}(B_1)$ and $Z_k\to Z$ in $L^p(B_1)$. The limit is harmonic,
satisfies $\Pi_{\ge2}(\partial_r Z-Z|_S)=0$, and has
$\mathcal M(Z)=0$. For a spherical harmonic $Y_\ell$ of degree $\ell$,
Green's identity with its harmonic extension $r^\ell Y_\ell$ gives
\[
\int_S Y_\ell(\partial_r Z-Z|_S)=(\ell-1)\int_S Y_\ell Z.
\]
For $\ell\ge2$, the projected boundary condition makes the
left-hand side vanish, so the corresponding trace coefficients
are zero. The moment conditions give the same conclusion for
degrees zero and one. Hence $Z|_S=0$, and uniqueness for the
harmonic Dirichlet problem gives $Z=0$. Since $Z_k\to0$ in
$L^p(B_1)$, the preceding estimate gives
$\|Z_k\|_{W^{2,p}(B_1)}\to0$, a contradiction.
\end{proof}

For the unprojected homogeneous harmonic Robin problem, the identity
\[
(\partial_r-1)(r^\ell Y_\ell)\big|_S=(\ell-1)Y_\ell
\]
shows that the kernel consists exactly of the degree-one modes.

\subsection{Local stability near the ball}
\label{subsec:low-modes-completion}

We write the nonlinear problem on $B_1$ as a perturbation of the
linear Robin problem. The projected estimates control the modes of
degree at least two, while the volume and centroid constraints
control the constant and degree-one modes.

\begin{lemma}\label{lem:nonlinear-Robin-reduction}
Under the assumptions of Theorem~\ref{thm:main2}, fix $n<p<\infty$ and
set $\sigma=1-1/p$. There exists $\eta_0>0$, depending only on the fixed
parameters and $p$, with the following property. Suppose that
$0<\eta\le\eta_0$ and that the normalized domain and solution admit
the radial graph and pullback in \eqref{eq:graph-pullback-definitions},
with $\|h\|_{C^3(S)}+\|\zeta_h\|_{C^3(\overline{B_1})}<\eta$.
Set $Z=\zeta_h$. Then
$\|\Delta Z\|_{L^p(B_1)}\le C_p\eta\|Z\|_{W^{2,p}(B_1)}$, and for
$k=1,2$,
\[
\|h\|_{W^{k-1/p,p}(S)}\le C_p\|Z\|_{W^{k,p}(B_1)}.
\]
The weak form and the projected Robin trace satisfy
\[
\begin{aligned}
\sup_{\substack{\varphi\in X_{p'}\\\|\varphi\|_{W^{1,p'}(B_1)}\le1}}|a_0(Z,\varphi)|
\le C_p\|\Pi_{\ge2}g_h\|_{W^{-1/p,p}(S)}+C_p\eta\|Z\|_{W^{1,p}(B_1)},
\end{aligned}
\]
and
\[
\|\Pi_{\ge2}(\partial_rZ-Z|_S)\|_{W^{\sigma,p}(S)}
\le\mathcal E_p+C_p\eta\|Z\|_{W^{2,p}(B_1)}.
\]
Here $C_p$ depends only on the fixed parameters and $p$, independently
of $\eta$.
\end{lemma}

\begin{proof}
We suppress the tildes on the normalized domain, solution and
Neumann datum throughout this proof.

\medskip\noindent\textbf{Step 1. Linearization and pullback of the interior equation.}
Let $\zeta=u-u_0$ and $Z=\zeta\circ\Phi_h$. The smallness of $h$ in
$C^3$ gives uniform $C^3$ bounds for $\Phi_h$ and its inverse.
Consequently $\|\zeta\|_{C^3(\overline\Omega)}\le C\eta$. Since
$T(A)=(\operatorname{tr}A)I-A$ is linear and $T(D^2u_0)=I$, we have
\[
T((1-t)D^2u_0+tD^2u)=(1-t)I+tB[u]>0,\qquad 0\le t\le1.
\]
The $C^3$ bound for $\zeta$ keeps the segment in a fixed compact
subset of the admissible cone. Applying the fundamental theorem
of calculus to $F(D^2u)=F(D^2u_0)=1$ gives
\[
\widetilde a^{ij}\zeta_{ij}=0,\qquad\widetilde a^{ij}
=\int_0^1 F^{ij}\bigl((1-t)D^2u_0+tD^2u\bigr)\,dt.
\]
Since the derivatives of $F$ are bounded on this compact set and
$F^{ij}(D^2u_0)=\frac{n-1}{n}\delta_{ij}$, we have
\(
\left\|
\widetilde a-\frac{n-1}{n}I
\right\|_{C^1(\overline\Omega)}
\le C\eta.
\)

Write $J=D\Phi_h$ and $K=J^{-1}$. The chain rule gives the equation
on $B_1$
\(
\widehat a^{k\ell}Z_{k\ell}+b^kZ_k=0,
\)
where
\[
\widehat a^{k\ell}
=(\widetilde a^{ij}\circ\Phi_h)K_{ki}K_{\ell j},
\qquad
b^k=(\widetilde a^{ij}\circ\Phi_h)
K_{\ell j}\partial_{y_\ell}K_{ki}.
\]
The $C^3$ bound on $h$ makes $\Phi_h$ close to the identity in
$C^3$. With the preceding bound for $\widetilde a$, this gives
\[
\left\|\widehat a-\frac{n-1}{n}I\right\|_{C^1(\overline{B_1})}
+\|b\|_{L^\infty(B_1)}\le C\eta.
\]
Separating $\frac{n-1}{n}\Delta Z$ from the lower-order and
coefficient perturbation terms yields
\begin{equation}\label{eq:Delta-zeta-h-small}
\|\Delta Z\|_{L^p(B_1)}\le C\eta\|Z\|_{W^{2,p}(B_1)}.
\end{equation}

\medskip\noindent\textbf{Step 2. Dirichlet relation and graph control.}
The zero Dirichlet condition expresses the boundary graph in terms
of the trace of the solution perturbation. Specifically,
\begin{equation}\label{eq:zeta-h-boundary}
z:=Z|_S=-\frac{h}{n-1}-\frac{h^2}{2(n-1)}.
\end{equation}
Since $1+h>0$, this is equivalent to
$h=\sqrt{1-2(n-1)z}-1$.
Applying the trace estimate at orders one and two, followed by
smooth composition, gives
\begin{align}
\|h\|_{W^{\sigma,p}(S)}&\le C_p\|Z\|_{W^{1,p}(B_1)},
\label{eq:h-controlled-weak}\\
\|h\|_{W^{1+\sigma,p}(S)}&\le C_p\|Z\|_{W^{2,p}(B_1)}.
\label{eq:h-controlled-by-zeta-h}
\end{align}

\medskip\noindent\textbf{Step 3. Oblique Robin identity and weak $W^{1,p}$ boundary estimate.}
On the sphere $S$, set $g_h=g\circ X_h$ and define
\[
s_h=\left(1+\frac{|\nabla_Sh|^2}{(1+h)^2}\right)^{1/2},
\qquad
\nu_h=\frac{\theta-\nabla_Sh/(1+h)}{s_h},
\qquad
\beta_h=(D\Phi_h)^{-1}\nu_h,
\]
where $\nu_h$ is the outward unit normal at $X_h(\theta)$, viewed
as a function of $\theta$. With $x=\Phi_h(y)$, the chain rule gives
$D_x\zeta=(D\Phi_h)^{-T}D_y Z$. Using
$Du_0(X_h)=(1+h)\theta/(n-1)$ in the Neumann condition, we obtain
\(
\beta_h\cdot\nabla Z
=g_h-\frac{1+h}{(n-1)s_h}.
\)
The Dirichlet relation \eqref{eq:zeta-h-boundary} then gives
\begin{equation}\label{eq:oblique-Robin-exact}
\beta_h\cdot\nabla Z-z=g_h-\frac1{n-1}+E(h),
\end{equation}
where $E(h)=\frac{h^2}{2(n-1)}+\frac{1+h}{n-1}\left(1-\frac1{s_h}\right)$.
The $C^3$ bound on $h$ also gives $\|\beta_h-\theta\|_{C^1(S)}\le C\eta$.

To estimate $E(h)$ in the negative-order trace norm, note that
\[
1-\frac1{s_h}
=\frac{|\nabla_Sh|^2}
{(1+h)^2s_h(s_h+1)}.
\]
Thus $E(h)=\mu_h h+V_h\cdot\nabla_Sh$,
where
\[
\mu_h=\frac{h}{2(n-1)},
\qquad
V_h=\frac{\nabla_Sh}{(n-1)(1+h)s_h(s_h+1)}.
\]
Both coefficients satisfy
$\|\mu_h\|_{C^1(S)}+\|V_h\|_{C^1(S)}\le C\eta$. Tangential
differentiation and the multiplier estimates of
Subsection~\ref{subsec:Robin-tools}, followed by
\eqref{eq:h-controlled-weak}, yield
\begin{equation}\label{eq:quadratic-error-negative}
\|E(h)\|_{W^{-1/p,p}(S)}
\le C_p\eta\|h\|_{W^{\sigma,p}(S)}
\le C_p\eta\|Z\|_{W^{1,p}(B_1)}.
\end{equation}

To obtain a weak boundary formulation, we match the normal
component of the oblique vector with that of the conormal vector.
Put $A=\frac n{n-1}\widehat a$ and
$\mathbf b=\frac n{n-1}b-\operatorname{div}A$. Then $A$ is symmetric,
$\operatorname{div}(A\nabla Z)+\mathbf b\cdot\nabla Z=0$, and
$\|A-I\|_{C^1}+\|\mathbf b\|_\infty\le C\eta$. On $S$ set
$\lambda_h=\frac{\beta_h\cdot\theta}{\theta\cdot A\theta}$. For $\eta$
small, $\lambda_h>0$ and $\|\lambda_h-1\|_{C^1(S)}\le C\eta$. Extend it
to $B_1$ by $\Lambda_h(r\theta)=1+\chi(r)(\lambda_h(\theta)-1)$.
With the definitions
\[
\mathbb A=\Lambda_h A,\qquad
\mathbf c=\Lambda_h\mathbf b-A\nabla\Lambda_h,\qquad
\tau_h=\beta_h-\mathbb A\theta\quad\text{on }S,
\]
we obtain
\begin{gather}
\operatorname{div}(\mathbb A\nabla Z)+\mathbf c\cdot\nabla Z=0,\qquad \tau_h\cdot\theta=0,
\label{eq:weak-interior-equation}\\
\|\mathbb A-I\|_{C^1}+\|\mathbf c\|_\infty+\| \tau_h\|_{C^1(S)}\le C\eta.
\label{eq:weak-coefficient-smallness}
\end{gather}

For $W\in W^{1,p}(B_1)$ (with $w=W|_S$) and $\varphi\in W^{1,p'}(B_1)$, define the bilinear form
\[
a_h^{\mathrm w}(W,\varphi)
=\int_{B_1}\mathbb A\nabla W\cdot\nabla\varphi
-\int_{B_1}(\mathbf c\cdot\nabla W)\varphi
+\langle\tau_h\cdot\nabla_Sw,\varphi|_S\rangle
-\int_S w\varphi,
\]
where $\langle\cdot,\cdot\rangle$ is the duality pairing between $W^{-1/p,p}(S)$ and $W^{1/p,p'}(S)$.
Integration by parts in \eqref{eq:weak-interior-equation} gives the
conormal boundary term. Adding the tangential term and using
\eqref{eq:oblique-Robin-exact}, we obtain for all
$\varphi\in W^{1,p'}(B_1)$
\begin{equation}\label{eq:weak-form-equation}
a_h^{\mathrm w}(Z,\varphi)=\left\langle g_h-\frac1{n-1}+E(h),\varphi|_S\right\rangle.
\end{equation}
The coefficient bounds in \eqref{eq:weak-coefficient-smallness}
give
\[
|a_h^{\mathrm w}(W,\varphi)-a_0(W,\varphi)|
\le C_p\eta\|W\|_{W^{1,p}(B_1)} \|\varphi\|_{W^{1,p'}(B_1)}.
\]
For $\varphi\in X_{p'}$, the trace of $\varphi$ annihilates the
constant and degree-one parts of $g_h$. The preceding comparison,
\eqref{eq:quadratic-error-negative}, and \eqref{eq:weak-form-equation}
give
\begin{equation}\label{eq:weak-data-bound}
\sup_{\substack{\varphi\in X_{p'}\\\|\varphi\|_{W^{1,p'}}\le1}}|a_0(Z,\varphi)|
\le C_p\|\Pi_{\ge2}g_h\|_{W^{-1/p,p}(S)}+C_p\eta\|Z\|_{W^{1,p}}.
\end{equation}

\medskip\noindent\textbf{Step 4. Strong $W^{2,p}$ projected Robin boundary estimate.}
For the strong Robin estimate, move the oblique correction to the
right-hand side of \eqref{eq:oblique-Robin-exact}
\[
\partial_rZ-z
=g_h-\frac1{n-1}+E(h)+(\theta-\beta_h)\cdot\nabla Z.
\]
Using the product and trace estimates in $W^{\sigma,p}$ together
with \eqref{eq:h-controlled-by-zeta-h}, we have
\[
\|E(h)\|_{W^{\sigma,p}}+\|(\theta-\beta_h)\cdot\nabla Z\|_{W^{\sigma,p}}
\le C_p\eta\|Z\|_{W^{2,p}},
\]
Applying $\Pi_{\ge2}$ removes the constant term and yields
\begin{equation}\label{eq:projected-Robin-zeta-h}
\|\Pi_{\ge2}(\partial_rZ-z)\|_{W^{\sigma,p}(S)}
\le\mathcal E_p+C_p\eta\|Z\|_{W^{2,p}(B_1)}.\qedhere
\end{equation}
\end{proof}

\begin{proof}[Proof of Proposition~\ref{prop:local-stability}]
Set $Z=\zeta_h$ and $\sigma=1-1/p$. We choose $\eta_p$ below and
take $\eta>0$ such that
\[
\|h\|_{C^3(S)}
+\|Z\|_{C^3(\overline{B_1})}<\eta\le\eta_p.
\]

The projected estimates require a bound for the low-order moments
$\mathcal M(Z)$. To obtain it, write the normalized domain as
\[
\widetilde\Omega
=\{r\theta:\theta\in S,\ 0\le r<1+h(\theta)\}.
\]
The volume and centroid normalization conditions give
\[
\int_S\bigl((1+h)^n-1\bigr)\,dS=0,
\qquad
\int_S\theta(1+h)^{n+1}\,dS=0.
\]
Expanding the integrands and using $\int_S\theta_i\,dS=0$ and
$\|h\|_\infty<\eta$, we obtain
\[
\left|\int_Sh\,dS\right|
+\sum_{i=1}^n
\left|\int_S\theta_i h\,dS\right|
\le C\int_S|h|^2\,dS
\le C_p\eta\|h\|_{L^p(S)}.
\]
By \eqref{eq:zeta-h-boundary},
\(
Z|_S=-\frac{h}{n-1}-\frac{h^2}{2(n-1)}.
\)
The moment bounds for $h$ and \eqref{eq:h-controlled-weak} therefore
give
\begin{equation}\label{eq:low-modes-zeta-h}
\mathcal M(Z)\le C_p\eta\|Z\|_{W^{1,p}(B_1)}.
\end{equation}
The same bound with $\|Z\|_{W^{2,p}(B_1)}$ on the right follows
from the inclusion $W^{2,p}(B_1)\subset W^{1,p}(B_1)$.

Applying Lemma~\ref{lem:weak-projected-Robin} with
\eqref{eq:weak-data-bound} and \eqref{eq:low-modes-zeta-h} gives
\[
\|Z\|_{W^{1,p}(B_1)}
\le
C_p\|\Pi_{\ge2}g_h\|_{W^{-1/p,p}(S)}
+C_p\eta\|Z\|_{W^{1,p}(B_1)}.
\]
For the strong estimate, Lemma~\ref{lem:projected-Robin} with
\eqref{eq:Delta-zeta-h-small}, \eqref{eq:projected-Robin-zeta-h}, and
\eqref{eq:low-modes-zeta-h} yields
\[
\|Z\|_{W^{2,p}(B_1)}
\le
C_p\mathcal E_p
+C_p\eta\|Z\|_{W^{2,p}(B_1)}.
\]
Choose $\eta_p\le\eta_0$ so that each coefficient $C_p\eta$ of the
error terms is at most $1/2$ whenever $\eta\le\eta_p$. Absorb those
terms on the left. Together with \eqref{eq:h-controlled-weak} this
proves \eqref{eq:local-weak-stability}. The strong estimate gives
\(
\|\zeta_h\|_{W^{2,p}(B_1)}
\le C_p\mathcal E_p,
\)
and \eqref{eq:h-controlled-by-zeta-h} gives
\eqref{eq:local-strong-stability}.

For the estimate in terms of $\delta_\infty$, use that
$\Pi_{\ge2}$ annihilates constants and is bounded on $W^{-1/p,p}(S)$
by duality. For any $c\in\mathbb R$,
\[
\|\Pi_{\ge2}g_h\|_{W^{-1/p,p}(S)}
\le C_p\|g_h-c\|_{L^p(S)}
\le C_p\|g_h-c\|_{L^\infty(S)}.
\]
Since $X_h$ parametrizes $\partial\widetilde\Omega$, the infimum of
the last norm over constants is the normalized defect
$\widetilde\delta_\infty=\delta_\infty/R_\Omega$, by
Lemma~\ref{lem:normalization-bounds}(ii). This gives
\eqref{eq:weak-uniform-stability} from \eqref{eq:local-weak-stability}.
The Sobolev--Morrey embeddings give the corresponding
$C^{0,\gamma}$ estimate.
\end{proof}

\subsection{Proofs of the stability theorems and corollaries}
\label{subsec:stability-proofs}
\label{subsec:higher-order-stability}

The qualitative reduction in Subsection~\ref{subsec:compactness-sphere}
places the small-defect case within the scope of
Proposition~\ref{prop:local-stability}. We use these estimates to
prove the stability theorems and then consider the averaged $L^p$
and Lipschitz defects.

\begin{proof}[Proof of Theorem~\ref{thm:main2}]
Fix $p=2n$. Decrease the threshold $\eta_p$ in
Proposition~\ref{prop:local-stability} so that $\eta_p<1/2$, and
let $\varepsilon_*>0$ be the corresponding threshold for
$\delta_\infty$ in Lemma~\ref{lem:compactness-sphere}.

If $\delta_\infty<\varepsilon_*$, set $\rho_-=1+\min_Sh$ and
$\rho_+=1+\max_Sh$. The radial graph gives
$B_{\rho_-}(0)\subset\widetilde\Omega\subset B_{\rho_+}(0)$.
By \eqref{eq:weak-uniform-stability} and the Sobolev--Morrey embeddings,
$\rho_+-\rho_-=\operatorname{osc}_Sh\le C\widetilde\delta_\infty$.
Rescaling and using Lemma~\ref{lem:normalization-bounds}(ii) give
\(
B_{R_\Omega\rho_-}(\bar x)\subset\Omega
\subset B_{R_\Omega\rho_+}(\bar x),
\)
and
\(
R_\Omega(\rho_+-\rho_-)\le C\delta_\infty.
\)
Since $\rho_->0$, the center $\bar x$ lies in $\Omega$.

If $\delta_\infty\ge\varepsilon_*$, choose any $x_0\in\Omega$ and set
$r_-=\operatorname{dist}(x_0,\partial\Omega)$ and
$r_+=\max_{x\in\overline\Omega}|x-x_0|$. These radii give the same
inclusions with center $x_0$, and the diameter bound gives
$r_+-r_-\le D_*\le(D_*/\varepsilon_*)\delta_\infty$.
\end{proof}

\begin{proof}[Proof of Theorem~\ref{thm:solution-boundary-stability}]
Fix $n<p<\infty$ and set $\gamma=1-n/p$.
Take $\varepsilon_p$ from Lemma~\ref{lem:compactness-sphere}
with the threshold $\eta_p$ in Proposition~\ref{prop:local-stability},
so that
\(
\varepsilon_p=\delta_{\infty,0}(\eta_p).
\)
If $\delta_\infty<\varepsilon_p$, the representation and smallness
from Lemma~\ref{lem:compactness-sphere} allow us to apply
Proposition~\ref{prop:local-stability}. The weak estimates follow
from \eqref{eq:weak-uniform-stability} and
Lemma~\ref{lem:normalization-bounds}(ii), and the higher-order Sobolev
estimate follows from \eqref{eq:local-strong-stability}. The embeddings
\[
W^{2,p}(B_1)\hookrightarrow C^{1,\gamma}(\overline{B_1}),\quad
W^{2-1/p,p}(S)\hookrightarrow C^{1,\gamma}(S),
\]
give the corresponding higher-order H\"older bounds.

To return to the original domain, we first undo the pullback.
The $C^2$ norms of $\Phi_h$ and its inverse are uniformly bounded,
and the Jacobian determinants are bounded away from zero. The chain
rule and change of variables give, for $k=1,2$,
\[
\|\widetilde u-u_0\|_{W^{k,p}(\widetilde\Omega)}
\le C_p\|\zeta_h\|_{W^{k,p}(B_1)}.
\]
We then undo the volume normalization and translation. The identity
\(
u(x)-q_\Omega(x)
=R_\Omega^2(\widetilde u-u_0)
\left(\frac{x-\bar x}{R_\Omega}\right)
\)
gives the scaling of the $L^p$ norms
\[
\|D^j(u-q_\Omega)\|_{L^p(\Omega)}
=R_\Omega^{2-j+n/p}
\|D^j(\widetilde u-u_0)\|_{L^p(\widetilde\Omega)},
\qquad j=0,1,2.
\]
The upper and lower bounds for $R_\Omega$ in
Lemma~\ref{lem:normalization-bounds}(i) therefore give
\begin{equation}\label{eq:original-domain-scaling}
\|u-q_\Omega\|_{W^{k,p}(\Omega)}
\le C_p\|\zeta_h\|_{W^{k,p}(B_1)},
\qquad k=1,2.
\end{equation}
Substitute the weak and strong estimates \eqref{eq:weak-uniform-stability}
and \eqref{eq:local-strong-stability} into \eqref{eq:original-domain-scaling}.
Using Lemma~\ref{lem:normalization-bounds}(i)--(ii) to control the
remaining scale factor, we obtain
\[
\|u-q_\Omega\|_{W^{1,p}(\Omega)}\le C_p\delta_\infty,
\qquad
\|u-q_\Omega\|_{W^{2,p}(\Omega)}\le C_p\mathcal E_p.\qedhere
\]
\end{proof}

The next corollary uses the averaged defect $\mathcal D_p(g;\Omega)$
in the radius-gap estimate of Theorem~\ref{thm:main2} and the
first-order estimates of Theorem~\ref{thm:solution-boundary-stability}.

\begin{corollary}\label{cor:Lp-defect-stability}
Under the assumptions of Theorem~\ref{thm:main2}, fix $n<p<\infty$.
There are constants $\varepsilon_p^{\mathrm{av}},C_p>0$ depending
only on the fixed class parameters and $p$, with the following
properties.
\begin{enumerate}[label=\textup{(\roman*)}, leftmargin=2em]
\item There exist $x_0\in\Omega$ and $0<r_-\le r_+$ satisfying
\[
B_{r_-}(x_0)\subset\Omega\subset B_{r_+}(x_0),
\qquad
r_+-r_-\le C_p\mathcal D_p(g;\Omega).
\]
\item Whenever $\mathcal D_p(g;\Omega)<\varepsilon_p^{\mathrm{av}}$, the normalized boundary admits the graph representation and pullback in \eqref{eq:graph-pullback-definitions}, and
\[
\|\zeta_h\|_{W^{1,p}(B_1)}+\|h\|_{W^{1-1/p,p}(S)}
\le C_p\frac{\mathcal D_p(g;\Omega)}{R_\Omega}.
\]
\item The perturbation on the original domain satisfies
\[
\|u-q_\Omega\|_{W^{1,p}(\Omega)}\le C_p\mathcal D_p(g;\Omega).
\]
\end{enumerate}
\end{corollary}

\begin{proof}[Proof of Corollary~\ref{cor:Lp-defect-stability}]
Fix $n<p<\infty$ and set $\gamma=1-n/p$. Use
Lemma~\ref{lem:compactness-sphere} with the threshold $\eta_p<1/2$
from Proposition~\ref{prop:local-stability} to choose $\varepsilon_*>0$
so that $\delta_\infty<\varepsilon_*$ implies the required smallness.
Set $\varepsilon_p^{\mathrm{av}}:=\kappa_p(\varepsilon_*)$, where
$\kappa_p$ is given by Lemma~\ref{lem:averaged-defect-smallness}.

For $\mathcal D_p(g;\Omega)<\varepsilon_p^{\mathrm{av}}$, that lemma
gives $\delta_\infty<\varepsilon_*$. The normalized pair therefore
admits the graph representation and pullback and satisfies the
hypotheses of Proposition~\ref{prop:local-stability}. In particular,
\[
\|\zeta_h\|_{W^{1,p}(B_1)}
+
\|h\|_{W^{1-1/p,p}(S)}
\le
C_p\|\Pi_{\ge2}g_h\|_{W^{-1/p,p}(S)}.
\]
Since $\Pi_{\ge2}$ annihilates constants and is bounded on the
negative-order trace space, the embedding
$L^p(S)\hookrightarrow W^{-1/p,p}(S)$ gives
\begin{equation}\label{eq:Lp-local-data-estimate}
\|\zeta_h\|_{W^{1,p}(B_1)}
+
\|h\|_{W^{1-1/p,p}(S)}
\le
C_p\inf_{c\in\mathbb R}
\|g_h-c\|_{L^p(S)}.
\end{equation}

To compare the right-hand side with the averaged defect, use the
surface Jacobian of $X_h(\theta)=(1+h(\theta))\theta$, given by
\[
J_h(\theta)
=
(1+h(\theta))^{n-1}
\left(
1+\frac{|\nabla_Sh(\theta)|^2}
{(1+h(\theta))^2}
\right)^{1/2}.
\]
The small $C^1$ norm of $h$ gives $C^{-1}\le J_h\le C$ and hence
$|\partial\widetilde\Omega|=\int_S J_h\,dS\le C|S|$. Changing
variables with $X_h$ gives, for every $c\in\mathbb R$,
\[
\|g_h-c\|_{L^p(S)}^p
\le
C\int_{\partial\widetilde\Omega}
|\widetilde g-c|^p\,dS.
\]
Taking the infimum, using the bound for the normalized boundary area,
and applying the scaling relation
$\mathcal D_p(\widetilde g;\widetilde\Omega)=R_\Omega^{-1}\mathcal D_p(g;\Omega)$
give
\[
\inf_{c\in\mathbb R}\|g_h-c\|_{L^p(S)}
\le C_p\frac{\mathcal D_p(g;\Omega)}{R_\Omega}.
\]
Substituting this into \eqref{eq:Lp-local-data-estimate} proves~(ii).

To estimate the radii, apply the Sobolev--Morrey embeddings to the
norms in (ii), using $p>n$. This gives
\[
\|\zeta_h\|_{C^{0,\gamma}(\overline{B_1})}
+
\|h\|_{C^{0,\gamma}(S)}
\le
C_p\frac{\mathcal D_p(g;\Omega)}{R_\Omega}.
\]
In particular,
$\operatorname{osc}_S h\le C_p\mathcal D_p(g;\Omega)/R_\Omega$.
Set $r_-=R_\Omega(1+\min_Sh)$ and $r_+=R_\Omega(1+\max_Sh)$.
The radial graph gives
$B_{r_-}(\bar x)\subset\Omega\subset B_{r_+}(\bar x)$ and
\[
r_+-r_-
=
R_\Omega\operatorname{osc}_S h
\le
C_p\mathcal D_p(g;\Omega).
\]
Since $r_->0$, $\bar x\in\Omega$. This proves (i) for small defect.
In the same case, (iii) follows from (ii),
\eqref{eq:original-domain-scaling} with $k=1$, and the lower bound
for $R_\Omega$ in Lemma~\ref{lem:normalization-bounds}(i).

If $\mathcal D_p(g;\Omega)\ge\varepsilon_p^{\mathrm{av}}$, choose any
$x_0\in\Omega$ and take $r_-=\operatorname{dist}(x_0,\partial\Omega)$
and $r_+=\max_{x\in\overline\Omega}|x-x_0|$. These radii give
$B_{r_-}(x_0)\subset\Omega\subset B_{r_+}(x_0)$ and satisfy
\[
r_+-r_-\le D_*
\le\frac{D_*}{\varepsilon_p^{\mathrm{av}}}\mathcal D_p(g;\Omega).
\]
For (iii) in this case, the uniform a priori bounds for $u$ and
$q_\Omega$ yield $\|u-q_\Omega\|_{W^{1,p}(\Omega)}\le C_p$, so
\[
\|u-q_\Omega\|_{W^{1,p}(\Omega)}
\le
\frac{C_p}{\varepsilon_p^{\mathrm{av}}}
\mathcal D_p(g;\Omega).
\]
Enlarging $C_p$ gives (iii) in both cases.
\end{proof}

For the higher-order estimates, the Lipschitz defect controls the
projected trace norm $\mathcal E_p$.

\begin{corollary}\label{cor:Lipschitz-stability}
Under the assumptions of Theorem~\ref{thm:main2}, fix $n<p<\infty$
and set $\gamma=1-n/p$. There exist constants $\delta_p,C_p>0$,
depending only on the fixed class parameters and $p$, such that if
$\delta<\delta_p$, the normalized boundary admits the graph
representation and pullback map in \eqref{eq:graph-pullback-definitions}
and the following estimate holds
\[
\|\zeta_h\|_{W^{2,p}(B_1)}
+\|h\|_{W^{2-1/p,p}(S)}
+\|u-q_\Omega\|_{W^{2,p}(\Omega)}\le C_p\delta.
\]
In particular, we have
$\|\zeta_h\|_{C^{1,\gamma}(\overline{B_1})}
+\|h\|_{C^{1,\gamma}(S)}\le C_p\delta$.
\end{corollary}

\begin{proof}[Proof of Corollary~\ref{cor:Lipschitz-stability}]
Let $\varepsilon_p$ be the threshold in
Theorem~\ref{thm:solution-boundary-stability}. Choose $\delta_p>0$
with $D_*\delta_p/2<\varepsilon_p$. Then $\delta<\delta_p$ implies
$\delta_\infty\le D_*\delta/2<\varepsilon_p$, so the graph and pullback
are available. The normalized Lipschitz defect is $\delta$ by
Lemma~\ref{lem:normalization-bounds}(ii). The uniform Lipschitz
bound for $X_h$ yields $[g_h]_{\operatorname{Lip}(S)}\le C\delta$.
Fix $\theta_0\in S$. Since $0<\sigma=1-1/p<1$, the difference-quotient
norm gives
\[
\|g_h-g_h(\theta_0)\|_{W^{\sigma,p}(S)}\le C_p\delta.
\]
Since $\Pi_{\ge2}$ annihilates constants and is bounded on
$W^{\sigma,p}(S)$, we have $\mathcal E_p\le C_p\delta$.
Theorem~\ref{thm:solution-boundary-stability} now gives the asserted
Sobolev and H\"older estimates, after enlarging $C_p$ if necessary.
\end{proof}

\section{Sharpness of the linear rate}
\label{sec:linear-rate-sharpness}

We construct volume- and centroid-normalized ellipsoids in a fixed
admissible class. For this family, the smallest concentric radius gap
and each of the three Neumann defects are of the same order.

\begin{proposition}[Sharpness]
\label{prop:linear-rate-sharpness}
Let $n\ge2$ and $0<\alpha<1$. There exist $t_0>0$ and a family of
solutions $\{(\Omega_t,u_t)\}_{0<t<t_0}$ in a fixed domain class of
Theorem~\ref{thm:main2} such that
$|\Omega_t|=|B_1|$ and $\int_{\Omega_t}x\,dx=0$. Set
\[
g_t=(u_t)_\nu,\qquad
\delta_{\infty,t}
=\inf_{c\in\mathbb R}\|g_t-c\|_{L^\infty(\partial\Omega_t)},\qquad
\delta_t=[g_t]_{\operatorname{Lip}(\partial\Omega_t)}.
\]
Let $\mathfrak r_t$ be the minimum of $r_+-r_-$ over all pairs
satisfying $B_{r_-}(z)\subset\Omega_t\subset B_{r_+}(z)$.
The minimum is attained at $z=0$, with $r_-$ and $r_+$ equal to
the shortest and longest semiaxis lengths, respectively. There
are constants $c,C>0$, independent of $t$, such that
$ct\le\delta_{\infty,t}\le Ct$, $ct\le\delta_t\le Ct$, and
$c\delta_{\infty,t}\le\mathfrak r_t\le C\delta_{\infty,t}$.
Moreover,
\begin{equation}\label{eq:sharpness-exact-limit}
\lim_{t\rightarrow0}\frac{\mathfrak r_t}{\delta_{\infty,t}}
=2(n-1).
\end{equation}
For each fixed $n<p<\infty$, we also have
\[
\mathcal D_p(g_t;\Omega_t)\approx t
\qquad\text{as }t\rightarrow 0.
\]
In this class, the radius-gap estimate cannot be improved uniformly
to little-$o$ of the uniform, Lipschitz, or averaged $L^p$ defect.
In particular, the linear exponent in
Corollary~\ref{cor:Lp-defect-stability} is optimal.
\end{proposition}

\begin{proof}
\textit{Construction of the family.}
Set $a=1/(n-1)$ and $E=\operatorname{diag}(1,-1,0,\ldots,0)$.
For $0<t<t_0<\min\{a/2,1/2\}$, define
\[
c_t=(1-t^2)^{-1/n},\qquad
A_t=c_t(aI+tE),\qquad d_t=(\det A_t)^{1/n}.
\]
Then $A_t$ is positive definite. We take
$\Omega_t=\{x:x^TA_tx<d_t\}$ and
$u_t(x)=\tfrac12(x^TA_tx-d_t)$. Since $\operatorname{tr}E=0$ and
$(n-1)a=1$, we have
\[
B[u_t]=c_t(I-tE)>0,\qquad
\det B[u_t]=c_t^n(1-t^2)=1.
\]
On $\partial\Omega_t$ we have $u_t=0$ and
$g_t(x)=|A_tx|>0$. The choice of $d_t$ gives
\[
|\Omega_t|=|B_1|\frac{d_t^{n/2}}{(\det A_t)^{1/2}}=|B_1|,
\]
and symmetry about the origin gives $\int_{\Omega_t}x\,dx=0$.

The radial function
\[
r_t(\theta)=\left(\frac{d_t}{\theta^TA_t\theta}\right)^{1/2}
\]
converges smoothly to $1$ as $t\rightarrow0$. For $t_0$ sufficiently
small, the ellipsoids therefore have uniform diameter, boundary
$C^{3,\alpha}$ chart, and tubular-neighborhood bounds. Also,
$D^2u_t=A_t$ and $\Delta u_t=\frac{n}{n-1}c_t$ is uniformly
bounded. Thus all the pairs $(\Omega_t,u_t)$ belong to a single
class of Theorem~\ref{thm:main2}.

\smallskip
\noindent\textit{The Neumann defects.}
The map $X_t(\theta)=d_t^{1/2}A_t^{-1/2}\theta$ parametrizes
$\partial\Omega_t$ and is uniformly bi-Lipschitz. Then
$g_t(X_t(\theta))=d_t^{1/2}(\theta^TA_t\theta)^{1/2}$.
The expansions
\[
c_t=1+O(t^2),\qquad A_t=aI+tE+O(t^2),\qquad d_t=a+O(t^2)
\]
give $g_t\circ X_t=a+\tfrac t2\theta^TE\theta+O(t^2)$ in $C^1(S)$.
In particular, the functions $f_t=(g_t\circ X_t-a)/t$ converge
uniformly to the nonconstant function
$\phi(\theta)=\tfrac12(\theta_1^2-\theta_2^2)$.

The extrema of $g_t$ correspond to the largest and smallest
eigenvalues $c_t(a+t)$ and $c_t(a-t)$ of $A_t$. Thus
\begin{equation}\label{eq:ellipsoid-uniform-defect}
\delta_{\infty,t}
=\frac{\sqrt{d_tc_t}}2
\bigl(\sqrt{a+t}-\sqrt{a-t}\bigr)
=\frac t2+O(t^3).
\end{equation}
Here the remainder follows from the evenness of $c_t$ and $d_t$,
with $c_0=1$ and $d_0=a$. The $C^1$ expansion and the uniform
bi-Lipschitz bounds for $X_t$ give $\delta_t\le Ct$. The values at
$X_t(e_1)$ and $X_t(e_2)$ differ by $t+O(t^3)$, while the distance
between these points is uniformly bounded. Hence $\delta_t\ge ct$.

For the averaged defect, let $J_t$ be the surface Jacobian of $X_t$.
Since $J_t\to1$ uniformly and $|\partial\Omega_t|\to |S|$, changing
variables in the definition of $\mathcal D_p$ gives
\[
\frac{\mathcal D_p(g_t;\Omega_t)}{t}
=\inf_{b\in\mathbb R}\left(\frac1{|\partial\Omega_t|}
\int_S|f_t(\theta)-b|^pJ_t(\theta)\,dS\right)^{1/p}.
\]
In particular,
\[
\begin{aligned}
\frac{(\min_S J_t)^{1/p}}{|\partial\Omega_t|^{1/p}}
\inf_{b\in\mathbb R}\|f_t-b\|_{L^p(S)}
&\le\frac{\mathcal D_p(g_t;\Omega_t)}{t}\\
&\le\frac{(\max_S J_t)^{1/p}}{|\partial\Omega_t|^{1/p}}
\inf_{b\in\mathbb R}\|f_t-b\|_{L^p(S)}.
\end{aligned}
\]
The distance to the constants in $L^p(S)$ is $1$-Lipschitz, so the
last two infima tend to $\inf_{b\in\mathbb R}\|\phi-b\|_{L^p(S)}$.
Consequently,
\[
\lim_{t\rightarrow0}\frac{\mathcal D_p(g_t;\Omega_t)}{t}
=\frac1{|S|^{1/p}}\inf_{b\in\mathbb R}\|\phi-b\|_{L^p(S)}>0.
\]
The positivity follows because $\phi$ is nonconstant and the constants
form a closed subspace of $L^p(S)$.

\smallskip
\noindent\textit{The optimal radius gap.}
The longest and shortest semiaxis lengths are
\[
a_{\max}(t)=\left(\frac{d_t}{c_t(a-t)}\right)^{1/2},
\qquad
a_{\min}(t)=\left(\frac{d_t}{c_t(a+t)}\right)^{1/2}.
\]
For any pair $B_{r_-}(z)\subset\Omega_t\subset B_{r_+}(z)$, the
diameter of $\Omega_t$ gives $r_+\ge a_{\max}(t)$, and its width
in a shortest-axis direction gives $r_-\le a_{\min}(t)$. The balls
of radii $a_{\min}(t)$ and $a_{\max}(t)$ centered at the origin
attain both bounds. Thus
\[
\mathfrak r_t=a_{\max}(t)-a_{\min}(t)=(n-1)t+O(t^2).
\]
The last expansion follows from
$a_{\max}(t)=1+t/(2a)+O(t^2)$ and
$a_{\min}(t)=1-t/(2a)+O(t^2)$. The explicit semiaxis lengths and
\eqref{eq:ellipsoid-uniform-defect} give
\[
\frac{\mathfrak r_t}{\delta_{\infty,t}}
=\frac{2}{c_t\sqrt{a^2-t^2}}.
\]
Letting $t\rightarrow0$ gives \eqref{eq:sharpness-exact-limit}, since
$c_t\to1$ and $a=1/(n-1)$.

For the uniform defect, an estimate
$\mathfrak r_t\le C\omega(\delta_{\infty,t})$ with $C$ independent of
$t$ and $\omega(s)=o(s)$ would contradict
$\mathfrak r_t\ge c\delta_{\infty,t}$. The same argument applies to the
Lipschitz and averaged defects, since for each fixed $n<p<\infty$,
\[
\mathfrak r_t\approx\delta_{\infty,t}
\approx\delta_t\approx\mathcal D_p(g_t;\Omega_t)\approx t .
\]
\end{proof}

\begin{remark}
The value $2(n-1)$ in \eqref{eq:sharpness-exact-limit} is the limiting
ratio for the ellipsoidal family constructed here. The optimal constant
in the radius-gap estimate of Theorem~\ref{thm:main2} remains
undetermined.
\end{remark}

\section*{Statement}
The authors used ChatGPT to suggest revisions to the wording and sentence structure. 
We compared the accepted revisions with the original text to check that the scientific meaning and strength of the claims were preserved. The authors approved the final wording and remain responsible for the manuscript.

\section*{Acknowledgements}
F. Jiang was supported by the National Natural Science Foundation of China (Grant No.\ 12271093) and the Jiangsu Provincial Scientific Research Center of Applied Mathematics (Grant No.\ BK20233002).

\bibliographystyle{amsplain}

\end{document}